\documentclass[11pt,a4paper]{article}

\usepackage[UKenglish]{babel}
\usepackage[titletoc,title]{appendix}
\usepackage{amsmath,amsfonts,amssymb,bm,amsthm, mathtools}
\usepackage[colorlinks,citecolor=blue,linkcolor=blue,pagebackref]{hyperref}
\usepackage{tikz, pgf, esint}
\usetikzlibrary{patterns}
\usetikzlibrary{math}
\usetikzlibrary{patterns}
\usepackage{graphicx}
\usepackage{enumerate}
\usepackage{xcolor,cancel}
\usepackage{longtable}
\usepackage{enumerate}
\usepackage{enumitem}
\usepackage{bbm}
\usetikzlibrary{shapes,arrows}
\usetikzlibrary{intersections,shapes.arrows}
\usepackage{caption}

\usepackage{nicefrac}

\numberwithin{equation}{section}
\newtheorem{theorem}{Theorem}[section]
\newtheorem{lemma}[theorem]{Lemma}
\newtheorem{corollary}[theorem]{Corollary}
\newtheorem{proposition}[theorem]{Proposition}

\theoremstyle{definition}

\newtheorem{definition}[theorem]{Definition}
\newtheorem{assumption}[theorem]{Assumption}
\theoremstyle{remark}
\newtheorem{remark}[theorem]{Remark}

\usepackage{nicefrac}

\newcommand{\R}{\mathbb{R}}
\newcommand{\Z}{\mathbb{Z}}
\newcommand{\N}{\mathbb{N}}
\newcommand{\E}{\mathbb{E}}
\newcommand{\PP}{\mathbb{P}}

\newcommand{\supp}{\operatorname{supp}}

\newcommand{\dist}{\operatorname{dist}}

\newcommand{\inn}{\mathrm{inn}}
\newcommand{\out}{\mathrm{out}}

\usepackage[T1]{fontenc}
\usepackage[top=1in, bottom=1in, left=1in, right=1in]{geometry}
\usepackage{fancyhdr}
\usepackage{relsize}%for resizing mathematical symbols

\usepackage{orcidlink}
\allowdisplaybreaks

\usepackage{pifont}
\renewcommand*{\backrefalt}[4]{%
\ifcase #1 %
No citations%
\or
\ding{43}~p.~#2%
\else
\ding{43}~pp.~#2%
\fi}

\title{Anderson localization by random Robin boundary conditions}

\begin{document}

\title{
Anderson localization in quantum waveguides\\via random Robin boundary conditions
}

\author{
Maryam Al Hajjar\,\orcidlink{0009-0000-5378-0301}\thanks{
CERAMATHS, Université Polytechnique Hauts-de-France,
Le Mont Houy 59313 Valenciennes Cedex 09,
France;
\text{maryam.hajjar@uphf.fr}
}
\and
Matteo Capoferri\,\orcidlink{0000-0001-6226-1407}\thanks{Dipartimento di Matematica ``Federigo Enriques'', Università degli Studi di Milano, Via C.~Saldini 50, 20133 Milano Italy \emph{and} Maxwell Institute for Mathematical Sciences, Edinburgh \&
Department of Mathematics,
Heriot-Watt University,
Edinburgh EH14 4AS,
UK;
\text{matteo.capoferri@unimi.it},
\url{https://mcapoferri.com}.
}
\and
Hatem Najar\,\orcidlink{0000-0003-0519-8987}\thanks{Department of Mathematics
Faculty of Science, Monastir University, Tunisia and Laboratory of Algebra, Geometry and Spectral Theory (LR11ES53).
\text{hatemnajar@yahoo.fr}.
}
\and
Matthias T\"aufer\,\orcidlink{0000-0001-8473-2310}\thanks{
CERAMATHS, Université Polytechnique Hauts-de-France,
Le Mont Houy 59313 Valenciennes Cedex 09,
France;
\text{Matthias.Taufer@uphf.fr}.
}
}

%%%% this removes footnote "crosses" by the authors' names
%\renewcommand\footnotemark{}
%%%%

%\date{version 1; July 2026; \LaTeX{ed} \today}
%\date{\today\vspace{-.75cm}}
\date{5 December 2026}

\maketitle

\begin{abstract}

We consider the Laplacian in an infinite $(d+1)$-dimensional waveguide with Dirichlet or Neumann boundary condition at the top of the strip and piece-wise constant Robin boundary condition at the bottom, with random Robin parameters. For such model, we establish Anderson localization at the bottom of the spectrum, obtain Lifschitz tails asymptotics, and a volume-optimal Wegner estimate, which, in turn, gives us local H\"older continuity of the integrated density of states. The proofs rely on a blend of novel analytical tools, including a quantitative unique continuation estimate from the boundary and a quadratic form version of Temple's inequality.

\


\

{\bf 2020 MSC classes:}
Primary
35P05.
Secondary 
35J05,
35J25,
35P15,
35R60,
60H25,
82B44.
\end{abstract}

\tableofcontents

\allowdisplaybreaks

\section{Introduction and statement of the problem}
\label{sec:introduction}

Quantum waveguides form an important class of models in mathematical physics.
They are used to describe the propagation of quantum particles, electromagnetic
waves, or acoustic waves in elongated structures whose transverse dimensions
are small compared with their longitudinal extension. Typical physical examples
include semiconductor quantum wires, thin layers, nano\-tubes, optical fibres,
planar electromagnetic guides, and vibrating plates. At the mathematical level, a quantum
waveguide is represented by an unbounded domain --- usually a strip, a tube or a
layer --- and the dynamics of a free particle is governed by a Laplace-type
operator supplemented with appropriate boundary conditions. The choice of
boundary condition is part of the model: Dirichlet conditions describe hard
confinement, Neumann conditions represent an ideally reflecting boundary, and
Robin conditions allow one to model an effective interaction between the
particle and the interface; see, for example,
\cite{ExnerKovarik2015,Jilek2007}.

In this paper, we consider a $(d+1)$-dimensional ($d\ge1$) infinite strip
\[
    \Gamma:=\R^d\times[0,h], \qquad h>0.
\]
We denote by $x\in\R^d$ the unbounded longitudinal variable and by
$y\in[0,h]$ the transverse variable, so that points of $\Gamma$ are
labelled by a pair $(x,y)$. 

When the boundary conditions are independent of $x$,
the corresponding operator is translation invariant in the longitudinal
direction. A partial Fourier transform in $x$, or equivalently separation of
variables, reduces the spectral analysis to a one-dimensional transverse
problem. Consequently, the spectrum is typically purely absolutely continuous
and occupies a half-line whose lower endpoint is the first transverse
eigenvalue. In such homogeneous setting there is no mechanism that would allow for the
confinement of the particle in the $x$-direction. Therefore, discrete spectrum is
empty.

This simple spectral picture changes significantly when translation invariance in the longitudinal variable
is broken. A local deformation of the geometry, a bend,
a twist, a bulge, the opening of a boundary window, or a local modification of
the boundary conditions may produce isolated eigenvalues below the bottom
of the essential spectrum. These eigenvalues describe bound states, and the
associated eigenfunctions decay as $|x|\to\infty$. 

The existence
of geometrically induced bound states in curved Dirichlet waveguides is by now
a classical phenomenon. Related effects have been established for guides with
combined Dirichlet, Neumann, and Robin boundary conditions, as well as for
window-coupled systems --- see
\cite{DittrichKriz2002,FreitasKrejcirik2006,KaruhangaMpirirwe2025}
and the references therein. In particular, the recent analysis of a
window-coupled guide with mixed Robin and Dirichlet conditions illustrates how
the boundary configuration may create a non-empty discrete spectrum and shift
the spectral threshold \cite{KaruhangaMpirirwe2025}.

\

Robin boundary conditions provide a particularly flexible way of introducing
an interaction supported on the boundary. In the convention used below, a
Robin condition has the form
\[
    \partial_\nu u+\omega\, u=0,
\]
where $\nu$ denotes the outward unit normal and $\omega$ is the Robin
coefficient. In contrast with a bulk potential, the interaction enters the
quadratic form through the trace of the wave function on the boundary. The
spectral effect of the Robin parameter depends both on its sign and on the adopted convention. A
spatially varying Robin coefficient can therefore be interpreted as an
effective perturbation in the longitudinal variable concentrated at the boundary.

The deterministic theory of waveguides with variable Robin coupling already
shows several features that are relevant for random models. J\'ilek considered
a straight planar strip with a Robin coefficient depending on the longitudinal
coordinate \cite{Jilek2007}. When the coefficient converges to a constant at
infinity, the essential spectrum is stable and its lower edge is determined by
the first eigenvalue of the limiting transverse operator. At the same time, a
suitable local weakening of the Robin interaction may generate eigenvalues
below that threshold. Thus, even in a geometrically straight guide, a
non-constant boundary interaction can act as an effective trapping mechanism.
The mode-matching analysis in \cite{Jilek2007} further illustrates the
dependence of the discrete eigenvalues and their eigenfunctions on the size and
strength of the boundary perturbation.

The interplay between Robin conditions and geometry has also been investigated
in curved domains. Exner and Minakov studied Robin Laplacians in infinite planar
domains and in curved waveguides, with particular emphasis on the existence of
bound states and on strong-coupling asymptotics
\cite{ExnerMinakov2014}. Their results show that the curvature of the boundary
enters the effective low-energy dynamics and may produce a rich discrete
spectrum when the Robin interaction is sufficiently attractive. These works
confirm that Robin boundary conditions are not merely a technical interpolation
between Dirichlet and Neumann conditions: they generate genuinely new spectral
effects and provide a natural setting in which boundary geometry and boundary
interaction influence each other.

\

In realistic structures the interface is rarely perfectly homogeneous.
Microscopic impurities, fabrication defects, surface roughness, and local
variations of material parameters naturally lead to random models. Randomness
in a waveguide can be introduced through a bulk potential, through random
geometric deformations, through twisting, or directly through the boundary
conditions. From the point of view of random operator theory, key questions 
revolve around the almost-sure spectrum, the integrated density of states,
the behaviour of the latter near spectral edges, and the possible occurrence
of Anderson localization.

Random quantum waveguides have been studied less extensively than standard
random Schr\"odinger operators on Euclidean space, partly because the geometry
of the boundary creates additional analytic difficulties. For randomly
deformed strips, Kleespies and Stollmann proved Lifshitz asymptotics and Anderson
localization near the lower fluctuation boundary
\cite{KleespiesStollmann2000}. In that setting, the random geometry produces
dense pure point spectrum near the bottom of the spectrum, with exponentially
localised eigenfunctions. Their work demonstrates that rare favourable
geometric configurations determine the low-energy density of states and can
initiate a multiscale analysis.  
In \cite{Najar2007}, Lifshitz asymptotics with exponent $1/2$ were established for acoustic operators in random waveguides. 

Random boundary conditions were considered by Najar in 
\cite{Najar2019}. More precisely, the model in \cite{Najar2019} is a
two-dimensional straight strip with a Dirichlet condition on one boundary and
a random alternation of Dirichlet and Neumann conditions on the other boundary.
The corresponding integrated density of states exhibits Lifshitz behaviour at
the bottom of the spectrum. The proof combines finite-volume spectral
estimates, information on the principal eigenvalue for mixed boundary
conditions, and a large-deviation argument. This result is especially relevant
for the present work because it shows that randomness acting only on the
boundary is sufficient to create the characteristic rare-event asymptotics of
random operators.

Let us emphasise that our model differs in an essential way from the standard alloy-type
Schr\"odinger operator $-\Delta+V_\omega$.
In the latter case, the random variables act multiplicatively in the interior of
the domain, whereas in the present setting the randomness is supported on a
codimension-one subset. Accordingly, several standard tools must be adapted.
For example, eigenvalue variation formulas involve boundary traces of
eigenfunctions, unique continuation arguments must be replaced by or supplemented
with quantitative boundary estimates, and a Wegner estimate requires control of
the mass of finite-volume eigenfunctions on the random part of the boundary.
At low energies, the dominant transverse mode is expected to induce an
effective one-dimensional random dynamics, but making this reduction rigorous
requires estimates on the contribution of the higher transverse modes.

Recent results on directional ballistic transport in quantum waveguides \cite{BDKMY2027}  provide a complementary perspective on the localization phenomena investigated in the present work.

\

In this paper we study a boundary-random model in
which boundary conditions have a Robin character while the Robin coefficient itself is random. 

\

The paper is structured as follows. Section~\ref{sec:introduction} introduces the model, notation, and almost sure spectrum. Section~\ref{sec:Main_results} presents, in an abridged form, our main results, which include Anderson localization near the bottom of the spectrum, Lifshitz tails, and a Wegner estimate. Section~\ref{sec:unique_continuation} establishes a Quantitative Unique Continuation estimate from the boundary, which is used in Section~\ref{sec:eigenvalue_lifting} to derive an Eigenvalue Lifting estimate. Section~\ref{sec:Wegner} proves the Wegner estimate, relying in particular on the Feynman--Kac representation and spectral shift estimates. Section~\ref{sec:temple_inequality} establishes a novel quadratic form version of Temple's inequality. Section~\ref{sec:Initial Scale Estimate} provides the Initial Scale Estimate, whereas Section~\ref{sec:multiscale_analysis} completes the multiscale analysis and establishes localization. Finally, conclude with a section where Lifshitz tails are proved, Section~\ref{sec:proof of Lifshitz}. 
% The paper is complemented by an appendix, Appendix~\ref{sec:appendix}, supplying a proof of the almost-sure character of the spectrum of our operators.

\subsection{Notation and definitions}

\begin{definition}
    For $L \in \N$, $L \geq 1$, and
$x_0\in\Z^d$ we set 
\[
    \Gamma_{L,x_0}:=\left(x_0+(0,L)^d\right)\times[0,h] \subset \R^{d+1},
    \qquad
    \Gamma_L:=\Gamma_{L,0}=(0,L)^d\times[0,h].
\]
% We are also going to need to define parts of the lower boundary, that is $d$-dimensional objects, and set for $L \in \N$, $L \geq 1$ and $x_0 \in \Z^d$
% \[
%     Q_{L,x_0}
%     :=
%     x_0
%     +
%     (0,L)^d
% \]
% and we implicitly identify $Q_{L,x_0}$ with the corresponding part on the lower boundary, that is with $Q_{L,x_0} \times \{0\}$ whenever reasonable.
\end{definition}

We are also going to need to define parts of the lower boundary, that is $d$-dimensional objects, and set for $x_0 \in \Z^d$
\[
    Q_{x_0}
    :=
    x_0
    +
    (0,1)^d
\]
and we tacitly identify $Q_{x_0}$ with the corresponding part on the lower boundary, that is with $Q_{x_0} \times \{0\}$ whenever reasonable.
If $d = 2$, the set $Q_{x_0}$ can be interpreted as a square sized patch of side length $1$ in the lower boundary with its ``south west corner'' based at $x_0$.
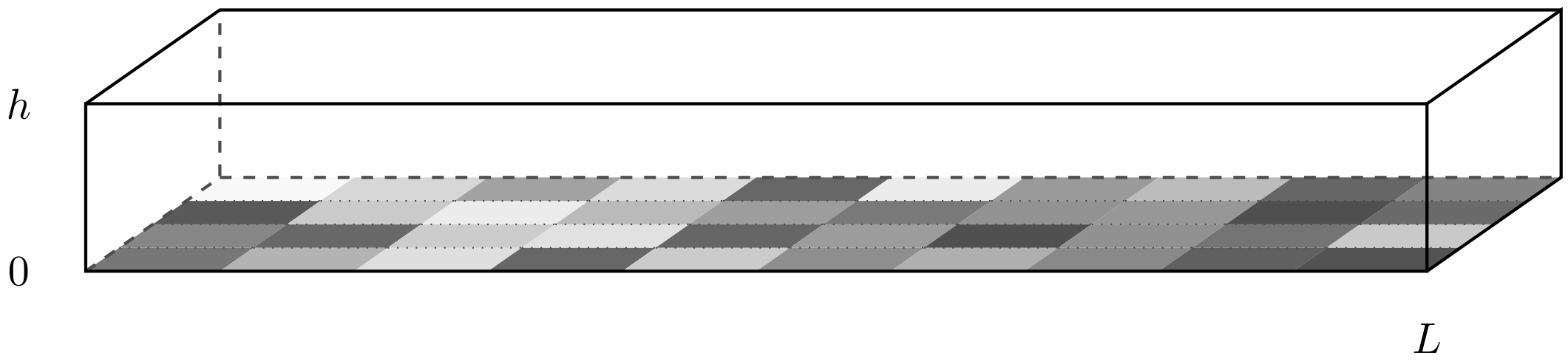
\begin{figure}
\centering
    \begin{tikzpicture}[scale=1.2]
\pgfmathsetseed{42}
    \def\L{10}   
    \def\h{1.25}    
    \def\P{4}    
    \def\x{0.7}

 \foreach \a in {0,...,9}{
    \foreach \b in {0,1,2,3}{
        \pgfmathparse{rnd}
        \definecolor{MyColor}{rgb}{\pgfmathresult,\pgfmathresult,\pgfmathresult}
        
        \fill[fill = MyColor!70]  
            (\a+0.25*\b,\x*0.25*\b) 
            -- 
            (\a+1+0.25*\b,\x*0.25*\b)
            --
            (\a+1+0.25*\b+0.25,\x*0.25*\b+\x*0.25) 
            -- 
            (\a+0.25*\b+0.25,\x*0.25*\b+\x*0.25) -- cycle
            ;
        \draw[dotted, black!70]  
            (\a+0.25*\b,\x*0.25*\b) 
            -- 
            (\a+1+0.25*\b,\x*0.25*\b)
            % --
            % (\a+1+0.25*\b+0.25,\x*0.25*\b+\x*0.25) 
            % -- 
            % (\a+0.25*\b+0.25,\x*0.25*\b+\x*0.25) -- cycle
            ;

    }
 }

%Large box
\draw[thick, dashed, black!70] (0,0) -- (1,\x) -- (1,\x+\h);
\draw[thick, dashed, black!70] (1,\x) -- (\L+1,\x);
\draw[thick] (0,0) -- (\L,0) -- (\L,\h) -- (0,\h) -- cycle;
\draw[thick] (\L,0) -- (\L+1, \x) -- (\L+1, \x+\h) --  (\L, \h);
\draw[thick] (\L+1,\h+\x) -- (1,\h+\x) -- (0,\h);

%Labels
\node at (-0.5,0) {$0$};
 \node at (-0.5,\h) {$h$};
 \node at (\L, -0.5) {$L$};

\end{tikzpicture}

    \caption{Illustration of the finite strip $\Gamma_L$ in dimension three, that is $d = 2$, with random Robin boundary conditions on the bottom.
    The shade of grey corresponds to the strength of the random Robin parameter.}
    \label{fig:strip_with_boundary_conditions}
\end{figure}

Upon fixing $\omega_+\in(0,+\infty)$, let
\[
    \omega=(\omega_j)_{j\in\Z^d}\in[0,\omega_+]^{\Z^d}=:\Omega
\]
be a family of independent and identically distributed random variables with common probability law $\mu$. We assume that
$\operatorname{supp}\mu\subset[0,\omega_+]$ and that
$0\in\operatorname{supp}\mu$. Then we define the random Robin coefficient to be piecewise
constant on the lower boundary, equal to $\omega_j$ on
$
Q_j = \left(j+(0,1)^d\right)\times\{0\}$.

\

Next, we introduce quadratic forms and operators defining our model.
\begin{definition}
We denote by $\mathcal{H}_\omega^{\operatorname{Dir}}$ the
quadratic form
\begin{equation}
    \mathcal{H}_\omega^{\operatorname{Dir}}(u,u)
      :=
      \int_{\Gamma} \lvert \nabla u(x,y) \rvert^2\,\mathrm{d}x\,\mathrm{d}y
      +\sum_{j\in\Z^d}\omega_j
        \int_{Q_{j}} \lvert u(x,0) \rvert^2\,\mathrm{d}x,
    \label{eq:intro-infinite-form}
\end{equation}
with form domain
\begin{equation}
    \mathcal{D}(\mathcal{H}_\omega^{\operatorname{Dir}})
      :=
      \left\{u\in H^1(\Gamma):u(x,h)=0
      \text{ for a.e. }x\in\R^d\right\},
    \label{eq:intro-infinite-domain}
\end{equation}
and by $H_\omega^{\operatorname{Dir}}$ the corresponding self-adjoint operator.
%with the closed, lower-semibounded form \eqref{eq:intro-infinite-form}, \eqref{eq:intro-infinite-domain}. 
Similarly, we define by $\mathcal{H}_\omega^{\operatorname{Neu}}$ the
quadratic form acting as~\eqref{eq:intro-infinite-form} but with form domain $\mathcal{D}(\mathcal{H}_\omega^{\operatorname{Neu}})
      :=
      H^1(\Gamma)$,
and by $H_\omega^{\operatorname{Neu}}$ the associated self-adjoint operator.
\end{definition}

\begin{remark}
    In differential terms, $H_\omega^{\operatorname{Dir}}$ and $H_\omega^{\operatorname{Neu}}$ act as $-\Delta$ in $\Gamma$, satisfy the random Robin condition
\begin{equation}
    \partial_\nu u(x,0)=-\omega_j\, u(x,0),
    \qquad x\in Q_{j},
    \label{eq:intro-robin-condition}
\end{equation}
on the lower boundary, and either Dirichlet or Neumann boundary conditions on the upper boundary.
Since the outward normal at $y=0$ is $-e_y$, condition
\eqref{eq:intro-robin-condition} can be equivalently rewritten as
\[
    -\partial_yu(x,0)+\omega_j u(x,0)=0,
    \qquad x\in Q_{j}.
\]
Thus, the randomness is supported entirely on the lower boundary and enters
the operator through the boundary trace.
\end{remark}

We also define restrictions to finite slabs.
\begin{definition}
    For $L\in\N$, we define the finite-volume quadratic form $\mathcal{H}_{\omega,L}^{\operatorname{Dir}}$ to be
\begin{equation}
\label{eq:intro-finite-form}
\mathcal{H}_{\omega,L}^{\operatorname{Dir}}(u,u)
      :=
      \int_{\Gamma_L} \lvert \nabla u(x,y) \rvert^2\,\mathrm{d}x\,\mathrm{d}y
      +\sum_{j\in [0,L)^d\cap \Z^d}\omega_j
        \int_{Q_{j}} \lvert u(x,0) \rvert^2\,\mathrm{d}x,
\end{equation}
with form domain
\begin{equation}
    \mathcal{D}(\mathcal{H}_{\omega,L}^{\operatorname{Dir}})
      :=
      \bigl\{u\in H^1(\Gamma_L):u(x,h)=0
      \text{ for a.e. }x\in(0,L)^d\bigr\},
    \label{eq:intro-finite-domain}
\end{equation}
and by $H_{\omega,L}^{\operatorname{Dir}}$ the corresponding self-adjoint operator.
Similarly, we define $\mathcal{H}_{\omega,L}^{\operatorname{Neu}}$ as the quadratic form acting as~\eqref{eq:intro-finite-form} in $H^1(\Gamma_L)$, and by $H_{\omega,L}^{\operatorname{Neu}}$ the corresponding self-adjoint operator. 
\end{definition}

This choice results in the introduction of additional Neumann boundary conditions on the vertical sides. 

\

% Since the arguments involving the two versions of our operators, $H_\omega^{\operatorname{Dir}}$ and $H_\omega^{\operatorname{Neu}}$ as well as their finite-volume versions ${H}_{\omega,L}^{\operatorname{Dir}}$ and ${H}_{\omega,L}^{\operatorname{Neu}}$, respectively, will share many analogies, further on we are going to simply write $H_\omega$ and $H_{\omega,L}$, referring to the choice of boundary conditions on the top of the strip only when necessary.

\begin{remark}
Let us observe straight away that, for many results, several constants will differ depending on whether we work with $H_\omega^{\operatorname{Dir}}$ or $H_\omega^{\operatorname{Neu}}$.
Clearly, both cases can always be accommodated in a uniform manner by taking the maximum or minimum of the corresponding constants. This way, all results hold with constants which are \emph{independent of the choice of the boundary conditions}. This fact will be always tacitly understood throughout: this is why the dependence on the choice of boundary conditions never appears in our statements.
\end{remark}

\begin{definition}
    We define the resolvent
\[
    R_L(\zeta):=(H_{\omega,L}-\zeta)^{-1}
\]
whenever $\zeta$ belongs to the resolvent set.
\end{definition}

Since $\Gamma_L$ is bounded,
the resolvent is compact. The operator $H_{\omega,L}$ has discrete spectrum and its eigenvalues are denoted by
\[
    E_1(H_{\omega,L})\leq E_2(H_{\omega,L})\leq\cdots
    \leq E_k(H_{\omega,L})\leq\cdots\longrightarrow+\infty\,,
\]
with account of multiplicities, and the corresponding eigenfunctions by
$\phi_k(H_{\omega,L})$. When there is no danger of confusion, we use the shorthand notation $(E_k,\phi_k)$.

\

A first spectral question is the determination of the almost-sure spectrum $\sigma(H_\omega)$. 

\subsection{The almost sure spectrum}
The families $\{H_\omega^{\operatorname{Dir}}\}_{\omega\in\Omega}$
	and $\{H_\omega^{\operatorname{Neu}}\}_{\omega\in\Omega}$
	are ergodic with respect to the action of $\mathbb Z^d$.
	Indeed, for each $k\in\mathbb Z^d$, define
	\[
	(T_k\omega)_j:=\omega_{j-k},
	\qquad
	(U_ku)(x,y):=u(x-k,y).
	\]
	Since the random variables $(\omega_j)_{j\in\mathbb Z^d}$
	are independent and identically distributed (i.i.d.),
	the action $(T_k)_{k\in\mathbb Z^d}$ is ergodic.
	Moreover, the operators $U_k$ are unitary and preserve
	the corresponding form domains. A change
	of variables yields the covariance relation
	\[
	H_{T_k\omega}^{\bullet}
	=U_kH_\omega^{\bullet}U_k^{-1},
	\qquad
	\bullet\in\{\operatorname{Dir},\operatorname{Neu}\}.
	\]
	Furthermore, the uniform boundedness of the coefficients,
	together with the trace theorem, ensures the measurability
	of both operator families. Consequently, by the standard non-randomness theorem for
	the spectra of ergodic self-adjoint operators
	\cite{Kirsch-07}, there exist deterministic closed sets
	$\Sigma^{\bullet}$, $\Sigma^{\bullet}_{\mathrm{pp}}$,
	$\Sigma^{\bullet}_{\mathrm{ac}}$, and
	$\Sigma^{\bullet}_{\mathrm{sc}}$ in $\mathbb R$ such that,
	almost surely,
	$$	\sigma(H_\omega^{\bullet})
		=\Sigma^{\bullet},\ \
		\sigma_{\mathrm{pp}}(H_\omega^{\bullet})
		=\Sigma^{\bullet}_{\mathrm{pp}},\ \
		\sigma_{\mathrm{ac}}(H_\omega^{\bullet})
		=\Sigma^{\bullet}_{\mathrm{ac}},\ \
		\sigma_{\mathrm{sc}}(H_\omega^{\bullet})
		=\Sigma^{\bullet}_{\mathrm{sc}},
	$$
	where $\sigma_{\mathrm{pp}}$, $\sigma_{\mathrm{ac}}$, and
	$\sigma_{\mathrm{sc}}$ denote the pure point spectrum, absolutely
	continuous spectrum, and singular continuous spectrum, respectively.
	The following lemma provides an explicit characterisation
	of the spectra of $H_\omega^{\operatorname{Dir}}$ and $H_\omega^{\operatorname{Neu}}$.
	
	\begin{lemma}
		\label{lem:almost sure spectra}
		Almost surely, the spectrum of $H_\omega^{\operatorname{Dir}}$ and $H_\omega^{\operatorname{Neu}}$
		satisfies
		\begin{equation}
			\label{equ:almost sure spectra}
			\sigma(H_\omega^{\operatorname{Dir}})
			=\sigma_{\operatorname{ess}}(H_\omega^{\operatorname{Dir}})
			=\Sigma^{\operatorname{Dir}}
			=[E_0^{\operatorname{Dir}},+\infty),
			\qquad
			E_0^{\operatorname{Dir}}:=\frac{\pi^2}{4h^2},
		\end{equation}
        and
		\begin{equation}
			\label{equ:almost sure spectra_2}
			\sigma(H_\omega^{\operatorname{Neu}})
			=\sigma_{\operatorname{ess}}(H_\omega^{\operatorname{Neu}})
			=\Sigma^{\operatorname{Neu}}
			=[E_0^{\operatorname{Neu}},+\infty),
			\qquad
			E_0^{\operatorname{Neu}}:=0.
		\end{equation}        
	\end{lemma}

 Lemma \ref{lem:almost sure spectra} follows from standard arguments, see for instance~\cite[Sections~1.2, 1.4, and~4.1.4]{Stollmann2001}.

\section{Main results}
\label{sec:Main_results}

In this section we formulate our three main results: Anderson localization, Lifschitz tails, and a Wegner estimate.

\subsection{Localization near the bottom of the spectrum}
Our first main result, the essential goal of our paper, establishes Anderson localization for our model of a waveguide with random Robin boundary condition.
\begin{theorem}[Anderson localization]
    \label{thm:localization_introduction}
    There exists $\delta>0$, depending only on $h$ and the law of the $\omega_j$ such that $\PP-a.s.$ the spectrum of $H_\omega$ is pure point in $I_0=[E_0, E_0+\delta ]$. Moreover, for every $E\in I_0$, any eigenfunction associated to $E$ decays exponentially almost surely.
\end{theorem}

Observe that Theorem~\ref{thm:localization_introduction} is about \emph{spectral} localization.
While stronger forms of localization including dynamical localization seem possible with the methods of this paper, we refrain from stating them as a theorem here, see also the discussion in Remark~\ref{rem:stronger_forms_of_localization}.

\

The proof of Theorem~\ref{thm:localization_introduction} is provided in Section~\ref{sec:multiscale_analysis}.

\subsection{Lifshitz tails}
\label{subsec:Lifshitz_tails_main_result}

Our second main result concerns the asymptotic behaviour of the integrated density of states of our system, namely, the so-called \emph{Lifschitz tails}.

\

For the ergodic random Schrödinger operator $H_\omega$  on $L^2(\mathbb{R}^d\times(0,h))$, the Integrated Density of States (IDS) is defined as the quantity
\begin{equation}
    \label{eq:IDS}
    N(E):=\lim_{L\to+\infty}\frac{1}{L^d}
    \#\left\{k\in\mathbb{N}^{*}:
    E_k(H_{\omega,L})\leq E\right\},
\end{equation}
where $E_k(H_{\omega,L})$ denotes the $k$-th eigenvalue of 
$H_{\omega,L}$, counted with multiplicity. Under suitable 
ergodicity assumptions, this limit exists almost surely at the 
continuity points of $N$ and defines a non-random, non-decreasing,
and right-continuous function (see, e.g., \cite{Pastur1973}). A fundamental question concerns the behavior of $N(E)$ near the bottom of the almost-sure spectrum \[ E_0=\inf\sigma(H_\omega)\,. \]

Lifshitz tails describe the asymptotic behavior of the IDS near $E_0$, see, e.g.,
\cite{KirschMartinelli1983,KirschSimon1986,Lifshitz1964,Simon1985}. Under suitable assumptions on the random potential, the IDS $N(E)$ exhibits
the Lifshitz asymptotic
\[
\lim_{E\to E_0^+}
\frac{\log |\log N(E)|}{\log(E-E_0)}
=-\frac d2.
\]
% Choosing $L\asymp(E-E_0)^{-1/2}$ 
In particular, this leads to the characteristic behavior
\[
N(E)\approx
\exp\!\left[-c(E-E_0)^{-d/2}\right],
\qquad c>0,
\qquad E\to E_0^+.
\]

We impose the following lower-tail hypothesis on $\mu$.

\begin{assumption}\label{ass:tail}
	Assume that for all sufficiently small
	$\varepsilon>0$ one has
	\begin{equation}
		\lim_{\varepsilon\to 0^+}
		\frac{
			\log\bigl|\log\mu([0,\varepsilon) )\bigr|
		}{
			\log\varepsilon
		}
		=0\,.
		\label{eq:tail-assumption}
	\end{equation}
\end{assumption}

\begin{remark}
    Condition \eqref{eq:tail-assumption} implies that
$0\in\operatorname{supp}\mu$ and is strictly stronger
than this support condition, as it imposes a quantitative
restriction on the decay of the lower tail of $\mu$
near the origin. It is satisfied, for example, whenever
$\mu([0,t])\geq c \,t^\kappa$ for all sufficiently small
$t>0$, with $c,\kappa>0$. It is also compatible with
a non-trivial atom at the origin.
\end{remark}

\begin{theorem}
	\label{Lifshitz}
	Under Assumption~\ref{ass:tail} we have
	\begin{equation}
		\lim_{\varepsilon\to 0^+}
		\frac{
			\log\bigl|\log N(E_0+\varepsilon)\bigr|
		}{
			\log\varepsilon
		}
		= -\frac d2.
		\label{eq:lower-lifshitz}
	\end{equation}
\end{theorem}

Let us observe that the asymptotic behavior would highlight the crucial role of the dimension $d$ of the boundary supporting the randomness, even though the operator acts on a \((d+1)\)-dimensional domain. The proof of Theorem \ref{Lifshitz} is given in Section~\ref{sec:proof of Lifshitz}.

 \subsection{Wegner estimate}
    Our third main result is a Wegner estimate for our model, that is, an upper bound on the expected number of eigenvalues of $H_{\omega,L}$ in small intervals.
    
    \begin{theorem}
    \label{thm:Wegner_introduction}
    Let $E_{\max} \geq 0$.
    Then for all $\zeta \in (0,1)$ there exists $C_W > 0$ and $L_0 > 0$ such that, for all $L \in \N$ with $L \geq L_0$, all $0 < \epsilon \leq \frac{1}{2}$, and all $E \leq E_{\max} $, we have
    \[
    \mathbb{E}
    \left[
        \#
        \left\{
            \text{eigenvalues of $H_{\omega,L}$ in $[E-\epsilon, E+\epsilon]$
            }
        \right\}
    \right]
    =
    \mathbb{E}
    \left[
        \operatorname{Tr}
        \left[
            \chi_{[E - \epsilon, E + \epsilon]}(H_{\omega, L})        
        \right]
    \right]
    \leq
    C_W
    \epsilon^\zeta
    L^{d}.
    \]
\end{theorem}

    Let us emphasise that Theorem~\ref{thm:Wegner_introduction} has the correct $L^d$ dependence on the volume. 
    In addition to its key role in proving localization, the importance of the above Wegner estimate is also reflected in the following corollary, establishing local Hölder continuity of the integrated density of states (defined in accordance with~\eqref{eq:IDS}) with every exponent up to $1$.

\begin{corollary}
    The integrated density of states $N \colon \R \to \R$ is locally Hölder continuous with any exponent $\zeta \in (0,1)$.
    More precisely, for every $E_{\max}  \geq 0$, every $\zeta \in (0,1)$, every $\epsilon \in (0,1/2)$, and every $E\leq E_{\max}$, we have
    \[
    N(E+\epsilon) - N(E)
    \leq
    \frac{C_W}{2^\zeta h} \epsilon^\zeta.
    \]
\end{corollary}

\begin{proof}
    We have
    \[
    N(E+\epsilon) - N(E)
    =
    \lim_{L \to \infty}
    \frac{\operatorname{Tr}
        \left[
            \chi_{(E, E + \epsilon]}(H_{\omega, L})      
        \right]}{h \, L^d}.
    \]
    By ergodicity, we know the above limit is constant almost surely and that it is equal to its expectation. By Theorem~\ref{thm:Wegner_introduction}, we can estimate its expectation by
    \[
    \mathbb{E}
    \left[
        N(E+\epsilon) - N(E)
    \right]
    \leq
    \frac{C_W}{2^\zeta h} \epsilon^\zeta,
    \]
    thus obtaining the claim.
\end{proof}

\begin{remark}
We merely obtain Hölder continuity and not Lipschitz continuity of the IDS because the Wegner estimate is not yet optimal in the length of the energy interval $\epsilon$.
It seems plausible to expect that an adaptation of methods from~\cite{CombesHK-07} would also lead to Lipschitz continuity of the integrated density of states.
The key ingredient would be Combes--Thomas estimates in $p$-Schatten class norms for boundary traces.
\end{remark}

The proof of the Wegner estimate is the subject of Section~\ref{sec:Wegner}.

\section{Quantitative unique continuation estimate from the boundary}
\label{sec:unique_continuation}

In this section we will state and prove a unique continuation estimate from the boundary of our (truncated) strip, a necessary ingredient for the Wegner estimate and -- eventually -- localization.

For this, we shall need the following auxiliary lemma.

\begin{lemma}
    \label{lem:one_dimensional_alpha}
    Let $\beta \in \R$, $h>0$, and let $\alpha : [0,h] \to \R$ be a function satisfying
    \begin{enumerate}
        \item[(i)]  
        $- \alpha'' (y) = \beta \,\alpha (y)$ and
        \item[(ii)] 
        either $\alpha(0) = 0$ or $\alpha'(0) = 0$\,.
    \end{enumerate}
    Then there exists a constant $C_h$ depending only on $h$ such that
    \begin{equation}
    \label{alpha inq}
    \int_0^h|\alpha(y)|^2 \,\mathrm{d}y
    \leq 
    C_h
    \left( |\alpha(h)|^2 +|\alpha'(h)|^2\right).
    \end{equation}
\end{lemma}

\begin{proof}
We will only address the condition $\alpha(0) = 0$; the condition $\alpha'(0) = 0$ is dealt with analogously. Let us distinguish three cases: $\beta=0$,
$\beta>0$, and $\beta<0$.

\

\emph{Case 1: $\beta=0$.}
Up to a multiplicative constant, the solution to (i) is $\alpha(y)=y$. It is easy to see that there exists $C_h>0$  --- for instance, $C_h=h$ --- such that
\[
   \int_0^h|\alpha(y)|^2\,\mathrm{d}y= \frac{h^3}{3} \leq C_h \left(|\alpha(h)|^2 +|\alpha'(h)|^2\right)= C_h\, (h^2+1)\,.
\]

\

\emph{Case 2: $\beta>0$.}
Up to a multiplicative constant, the solution to (i) is $\alpha(y)= \sin(\sqrt{\beta} y)$. Therefore,
to prove \eqref{alpha inq} we need to show that there exists $C_h>0$ such that
\begin{equation}
\label{eq:proof_one_dimensional_alpha_eq1}
 \int_0^h|\alpha(y)|^2 \,\mathrm{d}y= \frac{h}{2} -\frac{\sin(2\sqrt{\beta}\, h)}{4 \sqrt{\beta}} 
 \leq 
 C_h\left(\sin^2 (\sqrt{\beta}\,h) + \beta \cos^2(\sqrt{\beta}\,h)\right).
\end{equation}
Put 
\[
 Q(\beta):=\frac{   \frac{h}{2} -\frac{\sin(2\sqrt{\beta} h)}{4 \sqrt{\beta}}}{\sin^2 (\sqrt{\beta}\,h) + \beta \cos^2(\sqrt{\beta}\,h)}\,.
\]
Then to prove \eqref{eq:proof_one_dimensional_alpha_eq1} it suffices to show that $Q$ is uniformly bounded from above.

First, observe that $Q$ is continuous on $(0, \infty)$, since the denominator cannot be zero. Moreover, a straightforward Taylor expansion gives us
$$\displaystyle \lim_{\beta \to 0^+} Q(\beta)=\frac{h^3}{3(h^2+1)}\,.$$
On the other hand, since $|\sin t| \leq |t|$, we have
\[
  \frac{h}{2} -\frac{1}{4 \sqrt{\beta}} \sin(2\sqrt{\beta}\,h)\leq h
\]
and, for $\beta\ge 1$,
\[
\sin^2(\sqrt{\beta}\,h) + \beta \cos^2(\sqrt{\beta}\,h) \geq 1\,,
\]
so that $Q(\beta )\leq h$.
By continuity, the function $Q$ is thus uniformly bounded on $(0,+\infty)$. This implies \eqref{eq:proof_one_dimensional_alpha_eq1} and, in turn, \eqref{alpha inq}.

\

\emph{Case 3: $\beta<0$.}
Up to a multiplicative constant, the solution to (i) is $\alpha(y)= \sinh(\sqrt{|\beta|} y)$. Therefore, to prove \eqref{alpha inq}
we need to show that there exists $C_h>0$ such that
\begin{equation}
    \label{eq:proof_one_dimensional_alpha_eq2}
   \int_0^h|\alpha(y)|^2 \mathrm{d}y=\frac{\sinh(2\sqrt{|\beta|}\, h)}{4 \sqrt{|\beta|}} - \frac{h}{2} 
 \leq 
 C_h \left( \sinh^2(\sqrt{|\beta|}\,h) +| \beta |\cosh^2 (\sqrt{|\beta|}\,h)\right).
\end{equation}
Put 
\[
 Q(\beta):=\frac{  \frac{\sinh(2\sqrt{|\beta|} \,h)}{4 \sqrt{|\beta|}} - \frac{h}{2} }{\sinh^2(\sqrt{|\beta|}\,h)+|\beta|\cosh^2(\sqrt{|\beta|}\,h)}
\]
Then to prove \eqref{eq:proof_one_dimensional_alpha_eq2} it suffices to show that $Q$ is uniformly bounded from above.

First, observe that $Q$ is continuous on $(0, \infty)$, since the denominator cannot be zero. Moreover, a straightforward Taylor expansion gives us
$$\displaystyle \lim_{\beta \to 0} Q(\beta)=\frac{h^3}{3(h^2+1)}.$$
On the other hand, since $\sinh (2t) \leq 2 \cosh^2(t)$, for $|\beta|\ge 1$ we have
\[
 \frac{1}{4 \sqrt{|\beta|}} \sinh(2\sqrt{|\beta|} \,h)- \frac{h}{2} \leq \cosh^2(\sqrt{|\beta|}\, h)) \leq |\beta|\cosh^2(\sqrt{|\beta|}\, h))
\]
so that $Q(\beta )\leq 1$ on $[1,+\infty)$.
By continuity, $Q$ is thus uniformly bounded on $(0, \infty)$. This implies \eqref{eq:proof_one_dimensional_alpha_eq2} and, in turn, \eqref{alpha inq}. \qedhere
\end{proof}

We are now in a position to state the main result of this section which is a quantitative unique continuation theorem from the boundary.
It is the central ingredient in the subsequent proof of the Wegner estimate in Section~\ref{sec:Wegner} and can be understood as a uniform  observability estimate from the boundary.

\begin{theorem}
    
\label{Unique_continuation_theorem}
Let 
$\phi$ be an eigenfunction of  ${H}_{\omega,L}$. Then for all $L \in \N$  and $\omega \in [0,\omega_+]^{\Z^d}$ 
%and $\lambda \leq E$
we have
\begin{equation}\label{Unique continuation}
   \int_{\Gamma_L}
    \lvert \phi(x,y) \rvert^2\,
    \mathrm{d}x\, \mathrm{d}y \leq 
    C_h\,(1 + \omega_+^2)
    \int_{(0,L)^d}
    \lvert \phi(x,0) \rvert^2\,
    \mathrm{d} x\,,
\end{equation}
where $C_h$ is a positive constant depending only on $h$.
\end{theorem}

We emphasize again that Theorem~\ref{Unique_continuation_theorem} holds regardless of the choice of Dirichlet or Neumann boundary conditions on the top of the strip by possibly taking the maximum of the resulting constants $C_h$.

\begin{remark}
   Note that the statement of Theorem~\ref{Unique_continuation_theorem} does not depend on the particular value of the eigenvalue $\lambda$ associated with the eigenfunction $\phi$. This is a special feature of the fact that we are working with the pure Laplacian. We do not believe this property will persist if a non-constant potential is added to the operator.\\
    Theorem~\ref{Unique_continuation_theorem} establishes a uniform boundary observability estimate, ensuring that the $L^2$-norm of each eigenfunction is controlled by its trace on the random Robin boundary. Physically, this implies that no nontrivial eigenmode can completely avoid interaction with the boundary disorder. Moreover, uniformly positive perturbations of the Robin parameters induce a volume-independent spectral shift, highlighting the sensitivity of the energy levels to boundary disorder and providing a key ingredient for Wegner estimates.
\end{remark}

\begin{proof}
To prove the lemma, let us perform a reduction to a one-dimensional problem.

Let  $-\Delta_d$ denote the Laplacian in $(0,L)^d$ with boundary conditions inherited from the restriction of $-\Delta$ from $\Gamma_L$ to $(0,L)^d$, and let $(\psi_k)_k$ be an orthonormal basis of eigenfunctions with corresponding eigenvalues $(\lambda_k)_k$.
Since $\phi$ is sufficiently regular, for every $y\in [0,h]$ we can write
% \begin{equation}
$
    \phi(\,\cdot\,, y)=\sum_k \alpha_k(y)\, \psi_k(\,\cdot\,)\,,
$
% \end{equation}
where 
\begin{equation*}
    \alpha_k(y)=\langle \psi_k, \phi( \,\cdot\,, y)\rangle_{L^2((0,L)^d)} =\int_{(0,L)^d} \psi_k(x) \,\phi(x,y)\, \mathrm{d}x\,.
\end{equation*}
In particular, 
\begin{equation}
\label{eq:proof_Unique_continuation_lemma_0}
\int_{(0,L)^d} |\phi(x,y)|^2 \,\mathrm{d}x = \sum_{k, l} \overline{\alpha_k(y)} \,\alpha_l(y) \int_{(0,L)^d} \overline{\psi_k(x)} \,\psi_l(x) \mathrm{d}x
=\sum_k |\alpha_k(y)|^2\,.
\end{equation}
Recalling that $-\Delta =-\partial^2_y -\Delta_d$, we have 
\begin{equation}
\label{eq:proof_Unique_continuation_lemma_1}
    \begin{array}{ccl}
       -\Delta \phi (x,y)  &=& \sum_k \left[ -\alpha''_k(y) \psi_k(x) + \alpha_k(y) (-\Delta _d \psi_k(x)) \right] \\
         & =& \sum_k \left( -\alpha''_k(y)  +  \lambda_k\alpha_k(y) \right)\psi_k(x) \,.
    \end{array}
\end{equation}
At the same time, since $\phi$ is an eigenfunction of the Laplacian in $\Gamma_L$ associated with the eigenvalue $\lambda$, we also have
\begin{equation}
\label{eq:proof_Unique_continuation_lemma_2}
 -\Delta \phi (x,y)=\lambda\, \phi(x,y) =\sum_k \lambda\,\alpha_k(y)\,\psi_k(x)\,.
\end{equation}
Combining \eqref{eq:proof_Unique_continuation_lemma_1} and \eqref{eq:proof_Unique_continuation_lemma_2} we get 
\begin{equation}
    -\alpha''_k(y)=(\lambda-\lambda_k)\,\alpha_k(y).
\end{equation}
Note that on the upper boundary $y=h$  the function $\alpha_k$ satisfies either Dirichlet boundary conditions, i.e. $\alpha_k(h)=0$, or Neumann boundary conditions, i.e. $\alpha_k'(h)=0$. 
Integrating \eqref{eq:proof_Unique_continuation_lemma_0} in $y$, we have
\begin{equation}
\label{eq:proof_Unique_continuation_lemma_4}
    \sum_k \int_0^h|\alpha_k(y)|^2 \,\mathrm{d}y = \int_{(0,L)^d}\int_0^h|\phi(x,y)|^2 \,\mathrm{d}y \, \mathrm{d}x.
\end{equation}
Furthermore, using the fact that $\phi\in H^2((0,L)^d \times [0,h])$, we have
\begin{equation}
\label{eq:proof_Unique_continuation_lemma_3}
   \sum_k |\alpha_k(0)|^2  = \int_{(0,L)^d}|\phi(x,0)|^2 \,\mathrm{d}x
\qquad
\text{and}
\qquad
    \sum_k |\alpha_k'(0)|^2  = \int_{(0,L)^d}| \partial_\nu \phi(x,0)|^2 \,\mathrm{d}x\,,
\end{equation}
where $\partial_\nu$ denotes the outwards pointing derivative.
In particular, with account of the Robin boundary conditions
\[
    \partial_\nu \phi(x,0) = - \omega_j \,\phi(x,0)
    \quad
    \text{whenever $x \in Q_{j}$},
\]
 and the bound $\lvert \omega_j \rvert \leq \omega_+$, almost surely, we conclude from \eqref{eq:proof_Unique_continuation_lemma_3} that
\begin{equation}
    \label{eq:relate_alpha_k_to_alpha_k'}    
    \sum_k |\alpha_k'(0)|^2
    =
    \int_{(0,L)^d}| \partial_\nu \phi(x,0)|^2 \,\mathrm{d}x
    \leq
    \omega_{+}^2
    \int_{(0,L)^d}| \phi(x,0)|^2 \,\mathrm{d}x
    =
    \omega_{+}^2\,
    \sum_k |\alpha_k(0)|^2\,.
\end{equation}
Now, Lemma~\ref{lem:one_dimensional_alpha} tells us that
\begin{equation}
    \label{eq:alpha_ODE_unchanged}
    \int_0^h|\alpha_k(y)|^2 \,\mathrm{d}y\leq C_h\,( |\alpha_k(0)|^2 +|\alpha'_k(0)|^2)
\end{equation}
with a constant $C_h$ which is independent of $k$. Note that in the statement of the lemma the role of $0$ and $h$ are interchanged.
By combining all of the above results we conclude
\begin{align*}
    \int_{\Gamma_L}
    \lvert \phi(x,y) \rvert^2\,
    \mathrm{d} x \, \mathrm{d} y
    &\overset{\eqref{eq:proof_Unique_continuation_lemma_4}}{=}
    \sum_k \int_0^h|\alpha_k(y)|^2 \,\mathrm{d}y
    \overset{\eqref{eq:alpha_ODE_unchanged}}{\leq}
    \sum_k
    C_h\,
    ( |\alpha_k(0)|^2 +|\alpha'_k(0)|^2)
    \\
    &\overset{\eqref{eq:relate_alpha_k_to_alpha_k'}}{\leq} 
    C_h\,(1 + \omega_+^2)
    \sum_k
    |\alpha_k(0)|^2
    \overset{\eqref{eq:proof_Unique_continuation_lemma_3}}{=}
    C_h\,(1 + \omega_+^2)
    \int_{(0,L)^d}
    \lvert \phi(x,0) \rvert^2\,
    \mathrm{d} x
    .
    \qedhere
\end{align*}
\end{proof}

\section{Eigenvalue lifting}
\label{sec:eigenvalue_lifting}

In this section, we will derive an eigenvalue lifting inequality from Theorem~\ref{Unique_continuation_theorem} in Section~\ref{sec:unique_continuation}.
The proof is inspired by~\cite[Theorem~4.1]{DickeV-23}.

\

Let $\epsilon_0>0$ and $\epsilon\in [0, \epsilon_0]$. We define $\mathcal{H}_{\omega, \epsilon, L}$ to be the quadratic form given by
\begin{equation}
\label{eq:quadratic_form_HomegatL}
    \mathcal{H}_{\omega, \epsilon, L}(u,u)
    :=
    \int_{\Gamma_L}|\nabla u(x,y)|^2\,\mathrm{d}x\,\mathrm{d}y
      +\sum_{j\in [0,L)^d\cap \Z^d}(\omega_j+\epsilon)
        \int_{Q_{j}}|u(x,0)|^2\,\mathrm{d}x
\end{equation}
 with form domain
 \begin{equation}
\label{eq:quadratic_form_HomegaL_domain}
   \mathcal{D}(\mathcal{H}_{\omega, \epsilon,L})=  \mathcal{D}(\mathcal{H}_{\omega ,L})\,.
\end{equation}
Observe that the quantity \eqref{eq:quadratic_form_HomegatL} is an analogue of \eqref{eq:intro-finite-form}, where each Robin parameter has been increased by $\epsilon$ uniformly.
Let $H_{\omega, \epsilon, L}$ be the self-adjoint operator associated with $\mathcal{H}_{\omega, \epsilon, L}$.

By the definition of $\mathcal{H}_{\omega, \epsilon, L}$, it is not hard to see that there exists $D\subset \mathbb{C}$, such that $[0, \epsilon_0] \subset D$ and $\mathcal{H}_{\omega, \epsilon, L}$ is densely defined and sectorial for all $\epsilon \in D$. Then,  $(\mathcal{H}_{\omega, \epsilon, L})_{\epsilon \in D}$ is a holomorphic family of type (a) in the sense of Kato \cite[p.~395]{Kato1995}. Moreover, the quadratic form is increasing in $\epsilon$, i.e.,
\begin{equation}
    \mathcal{H}_{\omega, \epsilon_1, L}(u,u) \leq \mathcal{H}_{\omega, \epsilon_2, L}(u,u) \qquad \text{for}\ \epsilon_1 \leq \epsilon_2\,,
\end{equation}
and we have 
\begin{equation}
\label{differentiation of the quadratic form}
  \left(  \frac{\mathrm{d}}{\mathrm{d}\epsilon} \mathcal{H}_{\omega, \epsilon, L}\right) (u,u)
  % = \lim_{t \to t_0} \frac{\mathcal{H}_{\omega, t, L} (u,u)-\mathcal{H}_{\omega, t_0 L} (u,u)}{t -t_0} 
  =  \sum_{j\in [0,L)^d\cap \Z^d}
        \int_{Q_{j}} \lvert u  (x,0) \rvert ^2\, \mathrm{d}x\,.
\end{equation}
Thus, $(H_{\omega, \epsilon, L})_{\epsilon \in D}$ is a holomorphic family of type (B) in the sense of Kato \cite[p.~395]{Kato1995} and $H_{\omega, \epsilon, L}$ is lower semi-bounded and has compact resolvent for $\epsilon \in [0, \epsilon_0]$. 
Let us denote by $E_k({H}_{\omega,\epsilon, L})=E_k(\epsilon)$ the eigenvalues of $H_{\omega, \epsilon, L} $ enumerated in increasing order with account of multiplicity.

\begin{theorem}\label{thm:eigenvalue_lifting}
Let $\epsilon_0>0$. 
% \footnote{It seems like $\epsilon_0$ is not necessary but this would require a little change in the proof.} 
There exists $C=C_{\epsilon_0, h, \omega_+}>0$ such that for all $L \in \N$, $\omega \in [0,\omega_+]^{\Z^d}$, $k \in \N$ and $\epsilon\in[0,\epsilon_0]$ we have
\begin{equation}\label{eigenvalue lifting eqt}
   E_k({H}_{\omega,\epsilon, L}) \geq   E_k({H}_{ \omega, L}) +C\,\epsilon.
\end{equation}
\end{theorem}

\begin{proof}
    Since $(H_{\omega, \epsilon,L})_{\epsilon \in D}$ is a holomorphic self-adjoint family of type (B) with compact resolvent, then by \cite[VII. Theorem 3.9, VII Remark 4.22]{Kato1995} there is a sequence of scalar-valued functions $\lambda_l(\epsilon)$ and a sequence of vector-valued functions $\psi_l(\epsilon)$, all holomorphic on $D$, such that for all $\epsilon\in D$ the $\lambda_l(\epsilon)$ represent all the eigenvalues of $H_{\omega, \epsilon, L}$ (repeated according with multiplicity) and the  $\psi_l(\epsilon)$ form a complete orthonormal family of associated eigenfunctions.

    The functions $E_k$ are obtained by connecting several $\lambda_l$'s in a continuous manner, i.e., $E_k$ may jump from one $\lambda_l$ to another at each crossing point between the different $\lambda_l$'s. Since the $\lambda_l$'s are analytic and $H_{\omega, \epsilon, L}$ is semi-bounded from below, there are at most finitely many points where these jumps occur. More precisely, there exist $M\in \N$, $l_1, ..., l_M \in \N$ and $0=\epsilon_1< ...< \epsilon_{M+1}=\epsilon_0$ such that 
    \begin{equation}
        E_k(\epsilon) =\lambda_{l_j}(\epsilon) \quad \text{for all} \quad \epsilon \in [\epsilon_j, \epsilon_{j+1}], \qquad j=1,\dots, M,
    \end{equation}
with the connection happening continuously. Therefore, the function $E_k$ is piecewise analytic. The argument from \cite[proof of VII, Theorem 4.21]{Kato1995} shows that 
\begin{equation}\label{differentiation of ev equality}
     \left(  \frac{\mathrm{d}}{\mathrm{d}\epsilon} E_k\right) (\epsilon)= \left(  \frac{\mathrm{d}}{\mathrm{d}\epsilon} \mathcal{H}_{\omega, \epsilon,L}\right) (\psi_l(\epsilon),\psi_l(\epsilon))
\end{equation}
if $E_k(\,.\,)=\lambda_l(\,.\,)$ in a neighborhood of $\epsilon$. Only at the points $\epsilon \in \{ \epsilon_1,..., \epsilon_{M+1}\}$, at which a crossing from one $\lambda_l$ to another occurs, the function $E_k(\,.\,)$ may not be differentiable. Hence, the identity \eqref{differentiation of ev equality} holds for all but (possibly) finitely many $\epsilon\in [0, \epsilon_0]$.

Resorting to the identity \eqref{differentiation of the quadratic form} we then obtain 
\begin{equation}\label{diff of the quadratic form w phi l}
    \left(  \frac{\mathrm{d}}{\mathrm{d}\epsilon} \mathcal{H}_{\omega, \epsilon,L}\right) (\psi_l(\epsilon),\psi_l(\epsilon)) =  \sum_{j\in [0,L)^d\cap \Z^d}
        \int_{Q_{j}} \lvert \psi_l \left(  \epsilon \right)  (x,0) \rvert ^2 \,\mathrm{d}x.
\end{equation}
By Theorem~\ref{Unique_continuation_theorem} we get
\begin{equation}\label{uc w normalized ef}
  \sum_{j\in [0,L)^d\cap \Z^d}
        \int_{Q_{j}} \lvert \psi_l \left(  \epsilon \right)  (x,0) \rvert ^2 \,\mathrm{d}x
       \geq  C \lVert \psi_l(H_{\omega, \epsilon, L}) \rVert _{L^2(\Gamma_L)}^2\geq C\,,
\end{equation}
where we used that $\lVert \psi_l(H_{\omega,\epsilon, L}) \rVert _{L^2(\Gamma_L)}^2=1$ and the constant $C$ depends only on $h$, $\omega_+$ and $\epsilon_0$.

Combining \eqref{differentiation of ev equality}--\eqref{uc w normalized ef}, we obtain 
\begin{equation}
\label{eq:proof_eigenvalue_lifting_1}
      \left(  \frac{\mathrm{d}}{\mathrm{d}\epsilon} E_k\right) (\epsilon)\geq C
\end{equation}
for all $\epsilon \in (0, \epsilon_0)\backslash  \{ \epsilon_2,..., \epsilon_{M}\}$. 

Finally, for fixed $\epsilon\in [0, \epsilon_0] $, let $\widetilde{M}\in \{1,...,M\}$ be the smallest integer such that $\epsilon_n >\epsilon$ for all $n>\widetilde{M}$. Then, by means of a telescopic argument, we eventually arrive at
\begin{align*}
    E_k(\epsilon) &= E_k(0)+\sum_{j=1} ^{\widetilde{M}-1} \int_{\epsilon_j}^{\epsilon_{j+1}}  \frac{\mathrm{d}}{\mathrm{d}s} E_k(s)\,\mathrm{d}s+ \int_{\epsilon_{\widetilde{M}}}^{\epsilon}  \frac{\mathrm{d}}{\mathrm{d}s} E_k(s)\,\mathrm{d}s 
    \overset{\eqref{eq:proof_eigenvalue_lifting_1}}{\geq}  E_k(0)+C\,\epsilon.
     \qedhere
\end{align*}   
\end{proof}

\section{Wegner estimate} \label{sec:Wegner}

Theorem~\ref{thm:eigenvalue_lifting} is the central ingredient for proving a Wegner estimate.
Note that from now on the parameter $\epsilon_0$, describing the maximal variation of the random variables $\omega_j$ for a given configuration, will be chosen as $\epsilon_0 = \frac{1}{2}$.

\begin{theorem}[Wegner estimate]
    \label{thm:Wegner}
    Let $E_{\max}  \geq 0$.
    Then for all $\zeta \in (0,1)$ there exists $C_W > 0$ and $L_0 > 0$ such that, for all $L \in \N$ with $L \geq L_0$, all $0 < \epsilon \leq \frac{1}{2}$, and all $E \leq E_{\max} $, we have
    \[
    \mathbb{E}
    \left[
        \operatorname{Tr}
        \left[
            \chi_{[E - \epsilon, E + \epsilon]}(H_{\omega, L})        
        \right]
    \right]
    \leq
    C_W
    \epsilon^\zeta
    L^{d}.
    \]
\end{theorem}

\begin{proof}
    The argument below follows
     the strategy from~\cite{TaeuferV-15}, see also~\cite{CapoferriT-25}.

\

For starters, let us introduce some notation. 
We define $\rho \in C^\infty(\R, [-1,0])$ to be a smooth, non-decreasing function such that $\rho = -1$ on $(-\infty, -\epsilon]$ and $\rho = 0$ on $[\epsilon, \infty)$, with $\lVert \rho' \rVert_\infty \leq \frac{1}{\epsilon}$.
After enumerating the lattice sites influencing the operator $H_{\omega,L}$ by
         \[
         k \colon \{1, \dots, L^d\}\to \Z^d,
         \quad
         n \mapsto k(n),
         \]
we define configurations $\tilde \omega^{(n, \epsilon)}(t) \in [0, \omega_+ + \epsilon]^{\Z^d}$ inductively via the recursive relations
         \begin{align*}
            \left(
                \tilde \omega^{(1,\epsilon)}(t)
            \right)_j
            &:=
             \begin{cases}
                t & \text{if $j = k(1)$},\\
                \omega_j & \text{otherwise},
             \end{cases}
             \\
            \left(
                \tilde \omega^{(n,\epsilon)}(t)
            \right)_j
            &:=
             \begin{cases}
                t & \text{if $j = k(n)$},\\
                \left(\tilde\omega^{(n-1, \epsilon)}\left(\omega_j + \epsilon \right) \right)_j & \text{otherwise}.
             \end{cases}
         \end{align*}
         In other words, the function $\tilde \omega^{(n, \epsilon)}$ is the rank-one perturbation of $\omega$ in the $k(n)$-th component with the additional condition that the random variables corresponding to $k(1), \dots, k(n-1)$ have already been ``inflated'' by $\epsilon$. 
Finally, we define
         \[
         \Theta_{n,\textcolor{black}{s}}(t)
         :=
         \operatorname{Tr}
         \left[
            \rho
            \left(
                H_{L, \tilde \omega^{(n, \textcolor{black}{s})}(t)} - E - 2 \epsilon
            \right)
         \right].
         \]

Using the eigenvalue lifting estimate from Theorem~\ref{thm:eigenvalue_lifting} and arguing as in \cite[Sec.~5]{CapoferriT-25}, one obtains
    \begin{equation}
        \label{eq:telescopic_sum}
    \mathbb{E}
    \left[
        \operatorname{Tr}
        \left[
            \chi_{[E - \epsilon, E + \epsilon]}(H_{\omega, L})        
        \right]
    \right]
    \leq
    \sum_{n = 1}^{L^d}
    \mathbb{E}
    \left[
            \Theta_{n,\textcolor{black}{s}}(\omega_{k(n)} + \textcolor{black}{s})
        -
            \Theta_{n,\textcolor{black}{s}}(\omega_{k(n)})
    \right],
    \end{equation}
\textcolor{black}{where $s:=\frac{4\epsilon}{C}$ and $C$ is the constant from Theorem~\ref{thm:eigenvalue_lifting}}.
Using the product structure of the probability space (recall that the random variables are independent), we can integrate every summand in the telescopic sum~\eqref{eq:telescopic_sum} with respect to the random variables $\omega_{k(n)}$, that is
    \[
    \mathbb{E}
    \left[
            \Theta_{n,\textcolor{black}{s}}(\omega_{k(n)} + \textcolor{black}{s})
        -
            \Theta_{n,\textcolor{black}{s}}(\omega_{k(n)})
    \right]
    =
    \mathbb{E}
    \left[
    \int_0^{\omega_+}
        \left[\Theta_{n,\textcolor{black}{s}}(\omega_{k(n)} + \textcolor{black}{s})
        -
            \Theta_{n,\textcolor{black}{s}}(\omega_{k(n)})\right]
    \mathrm{d}\mu(\omega_{k(n)})
    \right].
    \]
    Since the $\Theta_{n,\textcolor{black}{s}}$ are monotone and bounded, we can estimate the argument in the expectation as
    \[
    \int_0^{\omega_+}
        \left[\Theta_{n,\textcolor{black}{s}}(\omega_{k(n)} + \textcolor{black}{s})
        -
            \Theta_{n,\textcolor{black}{s}}(\omega_{k(n)})
        \right]
    \mathrm{d}\mu(\omega_{k(n)})
    \leq
    \lVert \nu_\mu \rVert_\infty 
    \textcolor{black}{\frac{4\epsilon}{C}}
    \left[
        \Theta_{n,\textcolor{black}{s}}\left(\omega_+ + \textcolor{black}{\frac{2}{C}}\right)
        -
        \Theta_{n,\textcolor{black}{s}}(0)
    \right],
    \]
    
    where $\nu_\mu$ denotes the density associated with the probability distribution $\mu$.
It now suffices to show that
    \[
    \Theta_{n,\textcolor{black}{s}}\left(\omega_+ + \textcolor{black}{\frac{2}{C}}\right)
        -
        \Theta_{n,\textcolor{black}{s}}(0)
    \leq
    \textcolor{black}{\widetilde C}\,
    \lvert \ln \epsilon \rvert^{d+1}
    \]
    for some constant $ \textcolor{black}{\widetilde C} > 0$, all $n \in \{1, \dots, L^d\}$, all $\omega \in [0, \omega_+]^{\Z^d}$, and all $0 < \epsilon \leq \frac{1}{2}$.
    This bound will be proved in Theorem~\ref{thm:SSF}.
\end{proof}

\begin{theorem}
    \label{thm:SSF}
    There is a constant $\widetilde C > 0$, depending only on $d$, $E_{\max}$, $\omega_+$, and $h$, such that for all $0 < \epsilon \leq \frac{1}{2}$ we have
    \[
    \Theta_{n,s}\left(\omega_+ + \frac{2}{C}\right) - \Theta_{n,s}(0)
    \leq
    \widetilde C\,
    \lvert
    \ln \epsilon \rvert^{d+1}.
    \]
\end{theorem}

Recall that the parameter $\epsilon$ implicitly appears in the definition of $\Theta_n$ through the function $\rho$, which satisfies $\lVert \rho' \rVert_\infty \leq \epsilon^{-1}$.

\

The proof of Theorem~\ref{thm:SSF} is rather lengthy, comprising a number of preparatory steps, and thus deserves a subsection of its own.

\subsection{Proof of Theorem~\ref{thm:SSF}}

The proof of Theorem~\ref{thm:SSF} relies on the so-called Lifshitz--Krein spectral shift function and Krein's trace identity.

\begin{proposition}
    Let $H_0$ and $H_1$ be two self-adjoint operators in a Hilbert space.
    Then, there exists a unique function $\R \ni \lambda \mapsto \xi(\lambda, H_0, H_1)$, called the \emph{Lifshitz--Krein spectral shift function}, with the following property.
    Let $g \in C^\infty(\R)$ with compactly supported derivative and such that $g(H_1) - g(H_0)$ is trace class.
    Then
    \[
    \operatorname{Tr} 
    [g(H_1) - g(H_0)]
    =
    \int_\R
    \xi(\lambda, H_1, H_0)\,
    \mathrm{d} g(\lambda)\,.
    \]
\end{proposition}

In fact, the existence of the Lifshitz--Krein spectral shift function even holds under more general assumptions on $g$, see~\cite{Yafaev2010}.

\

Henceforth, for fixed $\omega$, $L$, and $n$, we shall adopt the notation
\begin{equation}\label{def_H0_and_H1}
    H_1
    :=
    H_{L, \tilde \omega^{(n, s)}(\omega_{+} + \frac{2}{C})}
    ,
    \quad
    H_0
    :=
    H_{L, \tilde \omega^{(n, s)}(0)}.
\end{equation}

We are going to prove the following analogue of~\cite[Theorem~2.4 (ii)]{TaeuferV-15}.

\begin{theorem}
    \label{thm:bound_on_SSF}
    In the setting of the current paper, we have
    \[
    \int_\R
    \xi(\lambda, H_1, H_0)\,
    \mathrm{d} g(\lambda)
    \leq
    K_1\,
    \mathrm{e}^{E_{\max}  + \frac{1}{2}}
    +
    K_2
    \,
        \ln
        \left(
        1 + \frac{1}{\epsilon}
        \right)^{d+1}.
    \]
\end{theorem}

The key ingredient in the proof of Theorem~\ref{thm:bound_on_SSF} is the following result.
\begin{theorem}
\label{thm:bound_on_V_eff}
   Fix one lattice site $k \in \Z^d \cap \Gamma_L$, and denote by $H_1$ and $H_0$ the operator $H_{\omega, L}$ where the random variable $\omega_k$ has been set to $\omega_+ + \frac{2}{C}$ and to $0$, respectively, and by $H_1^{\Gamma_L}$ and $H_0^{\Gamma_L}$ their restrictions to $\Gamma_L$ with Neumann boundary conditions on the $\Gamma_L$-lateral boundaries.
    Then $\mathrm{e}^{-H_1^{\Gamma_L}}$ and $\mathrm{e}^{-H_0^{\Gamma_L}}$ are compact operators. 
    In particular, their difference is compact and the corresponding singular values $\mu_n$, enumerated in decreasing order, satisfy
    \begin{equation}
\label{eq:difference_singular_values}
    \mu_n
    \left(
        \mathrm{e}^{-H_1^{\Gamma_L}}
        -
        \mathrm{e}^{-H_0^{\Gamma_L}}
    \right)
    \leq
   C_{d,h}
    \exp
    \left(
        -\tilde C_{d,h}\,n^{\frac{1}{d+1}}
    \right)
    \quad
    \text{for all}
    \quad
    n \geq 1\,,
    \end{equation}
    where $C_{d,h}:=\mathrm{e}^{ \max \left \{ \pi^2, \frac{\pi^2}{h^2}\right\}}+\sqrt[4]{d}$ and $\tilde C_{d,h}:=\min\left\{\frac{\pi^2}{2}3^{-\frac{2d}{d+1}} h^{-\frac{2}{d+1}}, \frac{1}{8}\right\}$.
\end{theorem}

Before discussing the proof, let us discuss the strategy underpinning the proof.
By Weyl asymptotics, the eigenvalues of the operator $H_j^{\Gamma_L}$, $j \in \{0,1\}$, satisfy
    \[
    \lambda_n(H_j^{\Gamma_L})
    \geq
    C_d\,
    n^{\frac{2}{d+1}}\,
    (h\, L^d)^{-\frac{2}{d+1}}\,.
    \]
Now, if one assumes that Theorem~\ref{thm:bound_on_V_eff} holds, then the proof of Theorem~\ref{thm:bound_on_SSF} is analogous to that of \cite[Theorem~2.4]{TaeuferV-15}, with Theorem~2.1 therein replaced by Theorem~\ref{thm:bound_on_V_eff}. Thus, it only remains to prove Theorem~\ref{thm:bound_on_V_eff}.
The proof of the latter will rely on the Feynman--Kac formula and Dirichlet decoupling at a large scale, in a similar fashion to what happens in~\cite[Theorem~2.1]{TaeuferV-15}. However, some modifications will be in order due to the Robin boundary conditions and the different geometry.

\

Let us start with a preparatory lemma.

\begin{lemma}
 \label{lem:Weyl}
       Let $\mathcal{U} = [0, L_1]\times [0, L_2]\times ... \times  [0, L_d]\times [0,h]$ for $L_1,...,L_d\geq 1$ and $h>0$, and let $H^{\mathcal{U}}$ be the restriction of $H_0$ or $H_1$ to $\mathcal{U}$ with Neumann boundary conditions on $\partial \mathcal{U} $.
    Then the eigenvalues $\lambda_n(H^{\mathcal{U}})$, enumerated in increasing order and counting multiplicities, satisfy
    \begin{equation}
    \label{eq:lower_bound_on_eigenvalue}
            \lambda_n(H^{\mathcal{U}})
    \geq
   \frac{\pi^2}{2}\left(\frac{n}{|\mathcal{U}|}\right)^{\frac{2}{d+1}}-\max\left\{\pi^2,\frac{\pi^2}{h^2}\right\}.
    \end{equation}
\end{lemma}

Since imposing Dirichlet boundary conditions or Robin boundary conditions instead can only increase eigenvalues, the following immediately follows.

\begin{corollary}
    \label{Weyl_Dirichlet_and_Robin}
    The estimate~\eqref{eq:lower_bound_on_eigenvalue} holds verbatim if on parts of the boundary $\partial \mathcal{U}$ we replace Neumann boundary conditions with Dirichlet and/or Robin boundary conditions with positive Robin parameters.
\end{corollary}

\begin{proof}[Proof of Lemma~\ref{lem:Weyl}]
    The eigenvalues of $H^{\mathcal{U}}$ are of the form
    \[
     \lambda=\frac{\pi^2}{L_1^2}k_1^2+...+\frac{\pi^2}{L_d^2}k_d^2+\frac{\pi^2}{h^2}k_{d+1}^2,
    \]
    where $(k_1, ...,k_{d+1})\in \{0,1,2,...\}^{d+1}$.

    Let $E\in \R$.
    Then the eigenvalue counting function can be estimated as
    \begin{equation}
    \label{eq:proof_lem_Weyl_1}
        \begin{array}{lcl}
            N_{\mathcal{U}}(E) &:= & \#\left \{( k_1, ...,k_{d+1})\in \{0,1,2,...\} ^{d+1}: \frac{\pi^2}{L_1^2}k_1^2+...+\frac{\pi^2}{L_d^2}k_d^2+\frac{\pi^2}{h^2}k_{d+1}^2 \leq E\right\}  \\
             &  \leq & \#\left \{( k_1, ...,k_{d+1})\in \{0,1,2,...\} ^{d+1}: \frac{\pi^2}{L_j^2}k_j^2\leq E \text{ if } j\in\{1,...,d\} \text{ and }\frac{\pi^2}{h^2}k_{d+1}^2 \leq E
             \right\} \\
            & \leq& \left[\Pi_{j=1}^d \left(\frac{\sqrt{E}}{\pi}L_j+1 \right) \right]\left(\frac{\sqrt{E}}{\pi}h+1 \right)\leq \left[\Pi_{j=1}^d \left(\sqrt{2E+2\pi^2} \right)\frac{L_j}{\pi} \right]\left(\sqrt{2E+\frac{2\pi^2}{h^2} }\right)\frac{h}{\pi} 
             \\
            & \leq& \frac{\left(\Pi_{j=1}^d L_j\right) h}{\pi^{d+1}}\left(\sqrt{2E+2\pi^2} \right)^d\left(\sqrt{2E+\frac{2\pi^2}{h^2} }\right) \leq  \frac{|\mathcal{U}|}{\pi^{d+1}}\left(\sqrt{2E+2\max\left\{\pi^2,\frac{\pi^2}{h^2}\right\} } \right)^{d+1}.
        \end{array}
    \end{equation}
Since $n\leq N_{\mathcal{U}}(\lambda_n)$, the estimate \eqref{eq:proof_lem_Weyl_1} implies
\[
 \frac{n\pi^{d+1}}{|\mathcal{U}|}\le \left(\sqrt{2\lambda_n+2\max\left\{\pi^2,\frac{\pi^2}{h^2}\right\} } \right)^{d+1},
\]
which, in turn, gives us \eqref{eq:lower_bound_on_eigenvalue}.
\end{proof}

The Feynman--Kac formula provides explicit expressions for exponentials of Schrödinger operators in terms of expectations with respect to Brownian motions. 

\begin{definition}[Brownian motion in $\Gamma$]
    For $x \in \Gamma = \R^d \times [0,h]$, we denote by $(Z_t)_{t \geq 0}$ the $(d+1)$-dimensional Brownian motion in $\Gamma$, started at $x$, which is reflected at the boundaries $\R^d \times \{ 0 \}$ and $\R^d \times \{h\}$.
    Sometimes, we distinguish the first $d$ coordinates and the last coordinate by writing $Z_t = (X_t, Y_t)$, where $X_t$ is a $d$-dimensional and $Y_t$ a one-dimensional Brownian motion.
    We write $\E_x$ and $\PP_x$ for the corresponding expectation and probability measure.
    Furthermore, given a set $A \subset \Gamma$, we denote by $\tau_A$ the \emph{first hitting time of $Z_t$ in $A$}, that is $\tau_A := \inf \{ t \geq 0 \colon Z_t \in A \}$.
\end{definition}

In case of Dirichlet boundary conditions, the paths will be killed when they hit the boundary, whereas in the case of Neumann boundary conditions on flat surfaces they will be reflected.
In our situation, where Robin boundary conditions are imposed on parts of the boundary, the contributions of Robin components act through the so-called \emph{boundary local time}.

\begin{definition}[Boundary local time]
    Let $(Z_t) = (X_t, Y_t)_{t \geq 0}$ be a Brownian motion in $\Gamma$.
    The \emph{lower boundary local time} is the stochastic process $(\ell_t)_{t \geq 0}$ with values in Borel measures on the lower boundary $\R^d \times \{ 0 \}$, defined as
    \[
        \ell_t(Q)(Z)
        :=
        \lim_{\delta \to 0}
        \frac{1}{\delta}
        \int_0^t
        \mathbbm{1}_{\{ X_t \in Q \}} \, \mathbbm{1}_{\{0 \leq Y_t \leq \delta \}}\, \mathrm{d} t .
    \]
\end{definition}

\begin{proposition}
    \label{prop:Feynman-Kac}
    We have 
    \[
    (\mathrm{e}^{- H_{\omega,L}} f)(x)
    =
    \E_x 
    \left[
        \mathrm{e}^{- \sum_{j \in \Z^d} \omega_j \ell_1(Q_j)(Z)}
        f(Z_1)
    \right]
    \]
    in case of Neumann boundary conditions at the top of the strip, and
    \[
    (\mathrm{e}^{- H_{\omega,L}} f)(x)
    =
    \E_x 
    \left[
        \mathrm{e}^{- \sum_{j \in \Z^d} \omega_j \ell_1(Q_j)(Z)}
        \mathbbm{1}_{\tau_{(0,L)^d\times \{h\}} \geq 1}(Z)
        f(Z_1)
    \right]
    \]    
    in the case of Dirichlet boundary conditions at the top of the strip.
\end{proposition}

The first identity in Proposition~\ref{prop:Feynman-Kac} can for instance be found in~\cite[Theorem~4.2]{Akhlil-12}. 
The second identity, where Dirichlet boundary conditions are imposed on the top, can be obtained by imposing Robin conditions with a constant Robin parameter on the top of the strip, sending this parameter to $\infty$ and arguing by dominated convergence.
For older references on a Feynman-Kac formula with Robin boundary conditions, we also refer to~\cite{Sato-65,Papanicolaou-90}.

\

We are now in a position to prove Theorem~\ref{thm:bound_on_V_eff}.

\begin{proof}[Proof of Theorem~\ref{thm:bound_on_V_eff}]
    Throughout the proof, we adopt pieces of notation from~\cite{TaeuferV-15}.
    We need to show that the singular values of 
    \[
    V_{\mathrm{eff}}
    :=
    \mathrm{e}^{-H_1^{\Gamma_L}}
        -
    \mathrm{e}^{-H_0^{\Gamma_L}}
    \]
    decay faster than $C_{d,h} \exp ( - \tilde C_{d,h}  n^{\frac{1}{d+1}})$ for some constants $C_{d,h} , \tilde C_{d,h}  > 0$.

%     Firstly, we note that by Lemma~\ref{lem:Weyl}, the $n$-th largest singular value of $\exp(- H_j^{\Gamma_L})$ satisfies
%     \[
%     \mu_n
%     \left(
%         \mathrm{e}^{-H_j^{\Gamma_L}}
%     \right)
%     \leq
%     c_{d,h}
%     \exp
%     \left(
%         - \frac{\pi^2}{2}
%         h^{-\frac{2}{d+1}}
%         L^{-\frac{2d}{d+1}}
%         n^{\frac{2}{d+1}}
%     \right)
%     \leq
%      c_{d,h}
%     \exp
%     \left(
%         - \tilde   c_{d,h}
%         n^{\frac{1}{d}}
%     \right)
%     \]
%     if
%     \[
%     n \geq L^{\frac{2d^2}{d-1}},
%     \]
%     with $c_{d,h}=\exp\left(
%     % \frac{1}{2} 
%     \max \left \{ \pi^2, \frac{\pi^2}{h^2}\right\} \right)$ and $\tilde c_{d,h} =\frac{\pi^2}{2}h^{-\frac{2}{d+1}}$.
%     Clearly, upon increasing $c_{d,h}$ appropriately, the singular values of $V_{\mathrm{eff}}$ satisfy the same bound.\footnote{Maryam: Should $c_{d,h}$ be explicit or not?}

% So, it remains to estimate the singular values of $V_{\mathrm{eff}}
% $ for $n < L^{\frac{2d^2}{d-1}} \leq L^{4 d}$. 
This will be achieved by an $n$-dependent Dirichlet decoupling at a scale $R$ which itself will depend on $n$.
More precisely, for $R\geq 1$, let $H_0^\mathcal{R}$ and $H_1^\mathcal{R}$ be the restriction to $\mathcal{R}:=\Gamma_L \cap \left( (k + [-R,R+1]^d) \times [0,h] \right)$ of $H_0$ and $H_1$, respectively, where $k$ is the anchor of the tile on the lower boundary on which $H_0$ and $H_1$ differ, with the inherited boundary conditions on the top, the bottom, possibly on $\partial \Gamma_L$, and Dirichlet boundary conditions on the newly created boundary.
We write
        \[
        A_R
        :=
        \mathrm{e}^{- H_1^\mathcal{R}} - \mathrm{e}^{-H_0^\mathcal{R}}
        \quad
        \text{and}
        \quad
        D_R
        :=
        \mathrm{e}^{- H_1^{\Gamma_L}} - \mathrm{e}^{-H_0^{\Gamma_L}}
        -
        A_R.
        \]
    Firstly, we note that by Lemma~\ref{lem:Weyl}, we have
    \begin{equation}
\lambda_n(H_j^{\mathcal{R}})
    \geq
   \frac{\pi^2}{2}\left(\frac{n}{|\mathcal{R}|}\right)^{\frac{2}{d+1}}-\max\left\{\pi^2,\frac{\pi^2}{h^2}\right\}  \geq
   \frac{\pi^2}{2}\left(\frac{n}{h\,(2R+1)^d}\right)^{\frac{2}{d+1}}-\max\left\{\pi^2,\frac{\pi^2}{h^2}\right\}.
    \end{equation}
    Then, using $R\geq 1$,  the $n$-th largest singular value of $\exp(- H_j^{\mathcal{R}})$ satisfies
\begin{equation}
    \begin{array}{cl}
        \mu_n
    \left(
        \mathrm{e}^{-H_j^{\mathcal{R}}}
    \right)
   & \leq
    c_{d,h}
    \exp
    \left(
        - \frac{\pi^2}{2}
        h^{-\frac{2}{d+1}}
        (2R+1)^{-\frac{2d}{d+1}}
        n^{\frac{2}{d+1}}
    \right)    \\
   & \leq
    c_{d,h}
    \exp
    \left(
        - \frac{\pi^2}{2}
        h^{-\frac{2}{d+1}}
        (3R)^{-\frac{2d}{d+1}}
        n^{\frac{2}{d+1}}
    \right)    \\
     & \leq
    c_{d,h}
    \exp
    \left(
        -\tilde   c_{d,h}
        R^{-\frac{2d}{d+1}}
        n^{\frac{2}{d+1}}
    \right) ,  
    \end{array}
\end{equation}
  with $c_{d,h}=\exp\left( 
     \max \left \{ \pi^2, \frac{\pi^2}{h^2}\right\} \right)$ and $\tilde c_{d,h} =\frac{\pi^2}{2}3^{-\frac{2d}{d+1}} h^{-\frac{2}{d+1}}$.
% Here if we choose $R=n^{1/2d}$, we get
% \[
%  \mu_n \left(
%         \mathrm{e}^{-H_j^{\Gamma_L}}
%     \right) \leq  c_{d,h}
%     \exp
%     \left(
%         -  \tilde   c_{d,h}
%         n^{\frac{1}{d+1}}
%     \right).
% \]

% As before, the singular values of $A_R$ can be bounded by Weyl asymptotics as
        % \[
        % \mu_n(A_R)
        % \leq
        % c_{d,h} \exp(-\tilde c_{d,h}\,n^{1/d}).
        % \]
% Strictly speaking, here we apply Lemma~\ref{lem:Weyl} to the $R$-boxes, so the constants in the RHS of the last-displayed formula are affected by it. However, switching to constants for the $L$-boxes, which have a larger volume, make the inequality go in the ``right'' direction, thus obtaining the above bound with the same constants.
     
It remains to bound the norm of $D_R$.
% by a term of the form
%  \[
%     \lVert 
%     D_R
%     \rVert
%     \leq
%     C_d
%     \exp ( c_d\, n^{1/d}).
% \]
For this purpose, we use the Feynman--Kac formula to obtain
\begin{equation*}
    (D_R f)(x)
    =
    \E_x 
    \left[
        \left(
        \mathrm{e}^{- \sum_{j \neq k} \omega_j \ell_1(Q_j)(Z)}
        \mathrm{e}^{- (\omega_+ +2/C)\,\ell_1(Q_k)(Z)}
        -
        \mathrm{e}^{- \sum_{j \neq k} \omega_j \ell_1(Q_j)(Z)}
        \right)
        \mathbf{1}_{\tau_R < 1}(Z)        
        f(Z_1)
    \right]
\end{equation*}
in the case of Neumann boundary conditions on the top of the strip
and
\begin{multline*}
    (D_R f)(x)
    =
    \E_x 
    \left[
        \left(
        \mathrm{e}^{- \sum_{j \neq k} \omega_j \ell_1(Q_j)(Z)}
        \mathrm{e}^{- (\omega_+ +2/C)\, \ell_1(Q_k)(Z)}
        -
        \mathrm{e}^{- \sum_{j \neq k} \omega_j \ell_1(Q_j)(Z)}
        \right)
        \right.
\\
        \left.
        \times\mathbf{1}_{\tau_{(0,L)^d\times \{h\}} \geq 1}(Z)
        \mathbf{1}_{\tau_R < 1}(Z)
        f(Z_1)
    \right]
\end{multline*}
in the case of Dirichlet boundaries on the top of the box, where $k$ is the one boundary patch on which the boundary condition is changed and $\tau_R$ is the first hitting time of the boundary of the artificial $\mathcal{R}$-box. Recall that paths are ``killed'' at the Dirichlet boundary, reflected at the Neumann boundary, and behave as described above at the Robin boundary. Below, we have to subtract from the Dirichlet/Neumann Feynman--Kac the contribution coming from $A_R$ --- that is, paths that do not hit the artificial $\mathcal{R}$-boundary before time 1, namely whose hitting time $\tau_R$ is greater than or equal to $1$. We are left with the indicator function over the complementary set of paths, whose hitting time $\tau_R<1$. 

Since only paths $Z = (X,Y)$ where $X$ both hits the patch around $k$ and the boundary of the $\mathcal{R}$-box will contribute, let $\mathfrak{B}_R$ denote the event that the process $(X_t)_{t}$ both touches the pivotal patch around $k$ on the boundary and crosses the artificial $\mathcal{R}$-boundary before time $T = 1$.
In case of Neumann or Dirichlet boundary conditions on the top of the strip, we have
\begin{equation*}
    |D_R f|(x)
    \leq
    \E_x 
    \left[
        \mathrm{e}^{- \sum_{j \neq k} \omega_j \ell_1(Q_j)(Z)} \cdot 
       \left \lvert  
        \mathrm{e}^{- (\omega_++2/C)\ell_1(Q_k)(Z)}
        -1\right \rvert   
        % \mathrm{e}^{- \sum_{j \neq k} \omega_j \ell_1(Q_j)(Z)}
       \mathbf{1}_{\mathfrak{B}_R}(Z)         
      \lvert  f(Z_1)\rvert
    \right].
\end{equation*}

Applying Hölder's inequality yields
\begin{multline*}
    |D_R f|(x)
    \leq \left(
    \E_x 
    \left[
        \mathrm{e}^{-8 \sum_{j \neq k} \omega_j \ell_1(Q_j)(Z)}  \right]\right)^\frac{1}{8} \left(
    \E_x 
    \left[
       \left \lvert  
        \mathrm{e}^{- (\omega_++2/C) \ell_1(Q_k)(Z)}
        -1\right \rvert ^8\right]\right)^\frac{1}{8}
        \times
        \\
        \times
    \left(
    \E_x 
    \left[   \mathbf{1}_{\mathfrak{B}_R}(Z) \right]\right)^\frac{1}{4}     
      \left(
    \E_x 
    \left[    \lvert  f(Z_1)\rvert^2 \right]\right)^\frac{1}{2} 
   .
\end{multline*}
Since $\omega_j, \; \ell_1(Q_j) \geq0$ for every $j$, then the first two terms are bounded by $1$. 

Next, let us estimate $ \E_x 
    \left[   \mathbf{1}_{\mathfrak{B}_R}(Z) \right]=\PP_x(\mathfrak{B}_R)$. 
  Let $Z_t=(Z_t^{(1)},..., Z_t^{(d)})\in \R^d$ and let $\tau_r^{(j)}:=\inf \{ t>0, \; Z_t^{(j)}\notin (-R,R)\}$ be the exit time of the $j$-th coordinate from the interval $(-R,R)$.
  %, where we choose
   % \[
    %r=\dist(Q_1(k), \partial \tilde Q_{2R}(j))
    %=
    %R - \frac{1}{2}
    %\]
%where $\partial \tilde Q_{2R}(j)$ is the boundary of the $d$-dimensional hypercube of side length $2R$, centered at the center of $Q_1(k)$ \footnote{Formally, in our notation, $\tilde Q_{2R}(j)$ can be expressed as $\tilde Q_{2R}(j) = Q_{2R}(k-(R-1/2)\vec{e})$, where $\vec{e}$ denotes the vector $(1,\dots, 1)$.}.
Then
\[
 \PP_0\{ \tau_R\leq 1\} \leq \PP_0 \left \{\bigcup_{j=1}^d  \{\tau^{(j)}_R\leq 1\} \right \} \leq \sum _{j=1}^d \PP_0\{ \tau^{(j)}_R\leq 1\}=d\, \PP_0\{ \tau^{(1)}_R\leq 1\}.
\]
The projection onto the first coordinate of $(Z_t)$ is a one-dimensional Brownian motion and by the reflection principle
\[
   \PP_0\{ \tau^{(1)}_R\leq 1\}= \PP_0\{| Z^{(1)}_1| \geq R\}=\frac{2}{\sqrt{2\pi}} \int_R^\infty \mathrm{e}^{-\frac{x^2}{2}}\mathrm{d}x \leq \frac{2}{\sqrt{2\pi}}  R^{-1} \mathrm{e}^{-\frac{R^2}{2}}.
\]
Recalling that $R\geq 1$, we get $\frac{2}{\sqrt{2\pi}}  R^{-1}\leq 1$. Hence 
\[
 \PP_0\{ \tau_R\leq 1\}\leq d \, \mathrm{e}^{-\frac{R^2}{2}}.
\]
All in all, we conclude that $\PP_x(\mathfrak{B}_R) \leq  d \,\mathrm{e}^{-\frac{R^2}{2}}$ and 
\[
    |D_R f|(x)
    \leq \sqrt[4]{d} \, \mathrm{e}^{-\frac{R^2}{8}}\left(
    \E_x 
    \left[    \lvert  f(Z_1)\rvert^2 \right]\right)^\frac{1}{2} = \sqrt[4]{d} \, \mathrm{e}^{-\frac{R^2}{8}}\left(
  (\mathrm{e}^\Delta |f|^2)(x)\right)^\frac{1}{2}.
\]
Here, $\Delta$ denotes the Laplacian on $\Gamma_L$ with Neumann boundary conditions everywhere (also if Dirichlet conditions had been imposed on the top of the strip before).
Now note that $\mathrm{e}^\Delta$ is an $L^1$ contraction. 
Indeed, by Corollary 2.16 and the subsequent paragraph in~\cite{Ouhabaz-05}, it is an $L^\infty$ contraction and, by duality and self-adjointness, also an $L^1$ contraction.
Consequently,
\[
  \lVert D_R f\rVert_2
    \leq \sqrt[4]{d}\, \mathrm{e}^{-\frac{R^2}{8}}\lVert
  (\mathrm{e}^\Delta |f|^2)\rVert_1^\frac{1}{2} \leq \sqrt[4]{d} \,\mathrm{e}^{-\frac{R^2}{8}}\lVert
  |f|^2\rVert_1^\frac{1}{2}=  \sqrt[4]{d} \, \mathrm{e}^{-\frac{R^2}{8}}\lVert
  f\rVert_2.
\]
To balance the two bounds obtained for $\mu_n(A_R)$ and $\lVert D_R\rVert$, we choose $R:= n^{\frac1{2d}}$ so that
\[
 \mu_n(A_R)\leq \exp\left( \max \left \{ \pi^2, \frac{\pi^2}{h^2}\right\} \right) \exp
    \left(
        - \frac{\pi^2}{2}3^{-\frac{2d}{d+1}} h^{-\frac{2}{d+1}}
        n^{\frac{1}{d+1}}
    \right)
\]
and
\[
 \lVert D_R\rVert\leq \sqrt[4]{d}  \exp\left(-\frac{1}{8}n^{\frac{1}{d}}\right) \leq \sqrt[4]{d}  \exp\left(-\frac{1}{8}n^{\frac{1}{d+1}}\right) .
\]
Then,
\begin{equation}
    \begin{array}{cc}
    \mu_n(V_{\operatorname{eff}})   & \leq  \exp\left( \max \left \{ \pi^2, \frac{\pi^2}{h^2}\right\} \right) \exp
    \left(
        - \frac{\pi^2}{2}3^{-\frac{2d}{d+1}}h^{-\frac{2}{d+1}}
        n^{\frac{1}{d+1}}
    \right)+\sqrt[4]{d} \,\exp\left(-\frac{1}{8}n^{\frac{1}{d+1}}\right) \\
         & \leq \left(\exp\left(  \max \left \{ \pi^2, \frac{\pi^2}{h^2}\right\} \right)+\sqrt[4]{d}  \right) \exp
    \left(
        - \min\left\{\frac{\pi^2}{2}3^{-\frac{2d}{d+1}}h^{-\frac{2}{d+1}}, \frac{1}{8}\right\}
        n^{\frac{1}{d+1}}
    \right).
    \end{array}
\end{equation}
Since we assumed $R= n^{1/2d}\geq 1$, the above estimate is valid for all $n\geq 1$.  
\end{proof}

We are now ready to prove Theorem \ref{thm:bound_on_SSF}.

\

Let us introduce the function $F_t:[0,\infty)\to [0,\infty)$ for $t>0 $ defined in accordance with
\[
 F_t(x):=\int_0^x (\exp(ty^{\frac{1}{d+1}} )-1) \,\mathrm{d}y.
\]
\begin{theorem}\label{thm:ssf_bounds}
Let $\xi$ be the spectral shift function for the pair of operators $H_0^{\Gamma_L}$ and $H_1^{\Gamma_L}$.
    \begin{itemize}
        \item[(i)] There exists a constant $K_1$, depending on $d$ and $h$, such that for small enough $t>0$ we have
        \[
         \int_{-\infty}^T F_t(|\xi(\lambda)|) \mathrm{d} \lambda \leq K_1\mathrm{e^T<\infty }.
        \]
        The parameter $t$ can be chosen to be $$t:= \min\left \{\frac{\pi^2}{4}3^{-\frac{2d}{d+1}} h^{-\frac{2}{d+1}}, \frac{1}{16} \right \},$$ 
        in which case
        $$K_1= 2^{d+1}(d+1)! \,\left(e^{ \max \left \{ \pi^2, \frac{\pi^2}{h^2}\right\}  } +\sqrt[4]{d}\right) \left ( \min\left\{\frac{\pi^2}{2}3^{-\frac{2d}{d+1}}h^{-\frac{2}{d+1}}, \frac{1}{8}\right\}\right)^{-d-1} .$$
        \item[(ii)] There exists constants $K_1,K_2$, depending only on $d$ and $h$, such that for any bounded function $f$ compactly supported within $(-\infty, \epsilon]$ we have
        \[
         \int f(\lambda) \xi(\lambda)\,\mathrm{d}\lambda  \leq K_1\mathrm{e}^\epsilon +K_2(\log(1+\lVert f\rVert _\infty ))^{d+1} \, \lVert f\rVert _1.
        \]
        One may choose $K_1$ as in part (i) and 
       $$K_2= \left( \min\left \{\frac{\pi^2}{4}3^{-\frac{2d}{d+1}} h^{-\frac{2}{d+1}}, \frac{1}{16} \right \}\right) ^{-d-1}.$$
    \end{itemize}
\end{theorem}

\begin{proof}
   (i) Using the invariance principle for the spectral shift function we have 
   \begin{equation*}
       \begin{array}{cc}
          \int_{-\infty}^T F_t(|\xi(\lambda, H_1^{\Gamma_L}, H_0^{\Gamma_L})|) \mathrm{d} \lambda  & \leq  \int_{-\infty}^T F_t(|\xi(\mathrm{e}^{-\lambda}, \mathrm{e}^{-H_1^{\Gamma_L}}, \mathrm{e}^{- H_0^{\Gamma_L}})|) \mathrm{d} \lambda  \\
            & \leq \mathrm{e}^T \int_{ \mathrm{e}^{-T}}^\infty  F_t(|\xi(s, \mathrm{e}^{-H_1^{\Gamma_L}}, \mathrm{e}^{- H_0^{\Gamma_L}})|) \mathrm{d} s. 
       \end{array}
   \end{equation*}
Then, using an estimate from \cite{Hundertmark2002} and Theorem \ref{thm:bound_on_V_eff}, we find 

\begin{equation*}
       \begin{array}{ll} \displaystyle
\int_{ -\infty}^\infty  F_t(|\xi(s, \mathrm{e}^{-H_1^{\Gamma_L}}, \mathrm{e}^{- H_0^{\Gamma_L}})|) \,\mathrm{d} s  \leq \sum_{n=1}^\infty \mu_n(V_{\operatorname{eff} } )(F_t(n)-F_t(n-1)) \\ 
\displaystyle
= 
% \sum_{n=1}^{N_0} \mu_n(V_{\operatorname{eff} } ) \int_{n-1}^n(\mathrm{e}^{ts^{\frac{1}{d+1}}} -1) \,\mathrm{d}s+ 
\sum_{n=1}^{\infty } \mu_n(V_{\operatorname{eff} } ) \int_{n-1}^n(\mathrm{e}^{ts^{\frac{1}{d+1}}} -1) \,\mathrm{d}s 
% \\ 
% \displaystyle
 \leq 
% N_0(\mathrm{e}^{tN_0^{\frac{1}{d+1}}} -1)+
C_{d,h} \sum_{n=1}^\infty \mathrm{e}^{(t-\tilde C_{d,h}) n^{\frac{1}{d+1}}} .
       \end{array}
   \end{equation*}
% where we use $\lVert V_{\operatorname{eff}} \rVert \leq 1$.
We choose 
\[
 t=\frac{1}{2}\tilde C_{d,h}= \min\left \{\frac{\pi^2}{4}3^{-\frac{2d}{d+1}} h^{-\frac{2}{d+1}}, \frac{1}{16} \right \}
\]
% and recall that $N_0=1 $, 
so that we obtain 
\[
\displaystyle
\int_{ -\infty}^\infty  F_t(|\xi(s, \mathrm{e}^{-H_1^{\Gamma_L}}, \mathrm{e}^{- H_0^{\Gamma_L}})|) \mathrm{d} s  
\leq
% \mathrm{e}^{\frac{\tilde C_{d,h}}{2}} -1+
C_{d,h} \sum_{n=1}^\infty \mathrm{e}^{(-\tilde C_{d,h}/2) n^{\frac{1}{d+1}}}.
\]
To estimate the term in the right hand side we use that
\begin{multline*}
    \sum_{n=1}^\infty \mathrm{e}^{(-\tilde C_{d,h}/2) n^{\frac{1}{d+1}}}\leq \int_0^\infty \mathrm{e}^{(-\tilde C_{d,h}/2) x^{\frac{1}{d+1}}} \mathrm{d}x \\=(d+1)\left( \frac{2}{\tilde C_{d,h}}\right) ^{d+1} \int_0^\infty \mathrm{e}^{-y}y^{d}\mathrm{d}y=(d+1)! \left(\frac{2}{\tilde C_{d,h}} \right) ^{d+1}.
\end{multline*}
We thus get
\[
\int_{ -\infty}^\infty  F_t(|\xi(s, \mathrm{e}^{-H_1^{\Gamma_L}}, \mathrm{e}^{- H_0^{\Gamma_L}})|) \mathrm{d} s\leq 
% 1+
(d+1)!\,C_{d,h} \left(\frac{2}{\tilde C_{d,h}} \right) ^{d+1} .
% \leq 2  \,(d+1)!\,C_{d,h} \left(\frac{2}{\tilde C_{d,h}} \right) ^{d+1}.
\]

(ii) The function $F_t$ is nonnegative and convex with $F_t'(0)=0$. Hence its Legendre transform $G_t$ is well defined and satisfies
\[
 G_t(y):= \sup_{x \geq0} \{xy-F_t(x)\} \leq y\left(\frac{\log(1+y)}{t} \right)^{d+1} \quad \text{for all } y\geq 0.
\]
Using Young's inequality with $\epsilon:= \sup \supp (f)$, we get
\[
 \int f(\lambda) \xi(\lambda)\mathrm{d}\lambda 
 \leq \int_{-\infty }^\epsilon 
F_t(\xi(\lambda)) \mathrm{d}\lambda+\int G_t(f(\lambda))\mathrm{d}\lambda.
\]
Using part (i), we find that the first integral is bounded from above by $K_1 \mathrm{e}^\epsilon$. For the second summand, we estimate
\[
 \int G_t(f(\lambda))\mathrm{d}\lambda\leq \int f(\lambda)\left(\frac{\log(1+f(\lambda))}{t} \right)^{d+1} \mathrm{d}\lambda \leq t^{-d-1}(\log(1+\lVert f\rVert _\infty ))^{d+1}  \lVert f\rVert _1. 
\]
By combining the two contributions and choosing $t$ as in the proof of part (i), one obtains the claim.
\end{proof}

As a consequence we can now also show the following:

\begin{proof}[Proof of Theorem \ref{thm:bound_on_SSF}]
Theorem \ref{thm:bound_on_SSF} now follows from Theorem \ref{thm:ssf_bounds}, with $g$ taken such that $g$ and $g'$ are compactly supported within $(-\infty,\epsilon]$ and $g'$ satisfies $\lVert g'\rVert \leq \frac{1}{\epsilon}$.
\end{proof}

\begin{proof}[Proof of Theorem \ref{thm:SSF}]
    Let $g(\cdot):=\rho_{E+2\epsilon}(\cdot):=\rho(\cdot-(E+2\epsilon))$. By our choice of $\rho$, the function $g$ has compact support in $(-\infty,E_{\max}  + \frac{1}{2}]$, $\lVert g'\rVert_\infty \leq \frac{1}{\epsilon}$ and $\lVert g'\rVert_1 = 1$. 
    $H_0$ and $H_1$, as defined in \eqref{def_H0_and_H1}, are lower semi-bounded operators with purely discrete spectrum and since $g$ has support in $(-\infty,E_{\max}  + \frac{1}{2}]$ the difference $g(H_1)-g(H_0)$ is trace class. By Theorem \ref{thm:bound_on_SSF} we have 
    \[
       \Theta_n \left(\omega_+ + \frac{2}{C}\right) - \Theta_n(0)
    \leq \operatorname{Tr}(g(H_1)-g(H_0))\leq K_1 \mathrm{e}^{E_{\max} + \frac{1}{2}} +K_2   \ln
        \left(
        1 + \frac{1}{\epsilon}
        \right)^{d+1}.
    \]

    Since $0 <\epsilon \leq 1/2$, then $1+\epsilon\leq \epsilon^{-1}$ which implies 
    \[
      \ln
        \left(
        1 + \frac{1}{\epsilon}
        \right)=\ln(1+\epsilon)-\ln(\epsilon)\leq -2\ln(\epsilon)=2 \lvert \ln\epsilon\rvert,
    \]
    and $1\leq |\ln\epsilon|\leq |\ln\epsilon|^{d+1}$.
    The latter two displayed formulae imply
     \[
       \Theta_n \left(\omega_+ + \frac{2}{C}\right) - \Theta_n(0)
    \leq ( K_1 \mathrm{e}^{E_{\max}  + \frac{1}{2}} +2^{d+1} K_2 )|\ln\epsilon|^{d+1}\,,
    \]
    which yields the claim.
\end{proof}

\section{A quadratic form version of Temple's inequality}
\label{sec:temple_inequality}

A classic strategy for proving initial scale estimates and Lifshitz tails is \emph{Temple's inequality}~\cite{Temple1928} see also instance~\cite[Section 6.1]{Kirsch-07} for a modern formulation, which states that for self-adjoint operators and functions $\psi$ satisfying 
\begin{equation}
\label{eq:smaller_than_E_2}
\langle \psi, A \psi \rangle
<
E_2(A)
\end{equation}
we have
\begin{equation}
\label{eq:Temple_classic}
    E_1(A)
    \geq
    \langle \psi, A \psi \rangle
    -
    \frac{\langle \psi, A^2 \psi \rangle - \langle \psi, A \psi \rangle^2}{E_2(A) - \langle \psi, A \psi \rangle}.
\end{equation}
The basic idea is to use~\eqref{eq:Temple_classic} with $\psi$ the test function which corresponds to all random variables taking their infimum, that is with pure Neumann lower boundary.
Inequality~\eqref{eq:smaller_than_E_2} can always be achieved by choosing the random variables even smaller, an operation which can only decrease the eigenvalues and is thus permitted for lower bounds.
The key argument is that in this case $\psi$ is a simple (constant) function and $\langle \psi, A \psi \rangle$
can be written as a perturbation of the infimum of the spectrum of $H_\omega$ by an averaged sum of the random variables $\omega_j$ corresponding to boundary patches within $\Gamma_L$ which can then be estimated using large deviation estimates, see the subsequent Section~\ref{sec:Initial Scale Estimate} where this strategy is explained in detail.

Beware that, a priori, expressions of the form $\langle \psi, A \psi \rangle$ will require $\psi$ to be in the operator domain of $A$, which is no longer the case if $A$ is a Laplacian with Robin boundary conditions and $\psi$ satisfies Neumann boundary conditions there.
However, the expression can still be interpreted in quadratic form sense.
The crux however is the expression $\langle \psi, A^2 \psi \rangle$ in~\eqref{eq:Temple_classic} which, even when interpreted in quadratic form sense would require $\psi$ to be in the operator domain of A.

So, we need a workaround which requires even less regularity and only asks $\psi$ to be in the form domain of $A$. 
The central idea is that the expression involving a quadratic term can be simplified using
\[
    \langle \psi, A^2 \psi \rangle - \langle \psi, A \psi \rangle^2
    =
    \langle \psi, A v \rangle
    \quad
    \text{where}
    \quad
    v
    =
    (A - \langle \psi, A \psi \rangle \mathrm{Id}) \psi \perp \psi.
\]
This still necessitates regularity of $v$, but now this formulation can be relaxed variationally, requiring only that $v \perp \psi$.
We note that this idea is closely inspired by~\cite{Grubisic-05} where a Temple-Kato inequality for quadratic forms is proved, however with resolvent terms appearing in the main result.
We also mention here~\cite{FujitaK-58, Kato-53} where Temple's inequality for quadratic forms is considered by identifying operators as a square $A^\ast A$ and using the (classic) Temple's inequality to infer information on $A$, and refer to~\cite[Section~6]{Simon-17} for an overview.

\begin{theorem}
    \label{thm:Temple_form}
    Let $h$ be a lower semibounded, closed, quadratic form and $\psi \in \mathcal{D}(h)$ with $\lVert \psi \rVert = 1$.
    Assume that $h[v] - h[\psi] \lVert v \rVert^2 > 0$ for all $v \in \mathcal{D}(h)$ with $v \perp \psi$.
    Then, for the self-adjoint operator $H$ associated with $h$, we have 
   \begin{equation}
\label{eq:temple_inequality_forms}
    \inf \sigma(H)
    \geq
    h[\psi]
    -
    \sup_{\substack{0 \neq v \in \mathcal{D}(h), \\v \perp \psi}}
    \frac{\lvert h(\psi,v) \rvert^2}{h[v] - h[\psi] \lVert v\rVert^2}\,.
     \end{equation}
\end{theorem}

\begin{proof}
 Let $\psi \in \mathcal{D}(h)$ with $\lVert \psi \rVert = 1$.   
Set $u=\alpha \psi +v$, where $\alpha \in \R$ (or $\alpha \in \mathbb{C}$) and $v \perp \psi$. Then,
\begin{equation}
\label{eq:proof_temple_1}
     \lVert u\rVert^2=\lVert \alpha \psi \rVert ^2+ \lVert v\rVert ^2
= \alpha^2+\lVert v\rVert ^2
\end{equation}
and
\begin{equation}
\label{eq:proof_temple_2}
 h[u]=\alpha^2 h[\psi] +2 \alpha\, h[\psi, v] +h[v].
\end{equation}
Define $$\epsilon :=   \sup_{\substack{0 \neq v \in \mathcal{D}(h), \\v \perp \psi}}
    \frac{\lvert h(\psi,v) \rvert^2}{h[v] - h[\psi] \lVert v\rVert^2}.$$
Then we get
\begin{equation}
\label{eq:proof_temple_3}
    \begin{array}{ccl}
       h[u]- (h[\psi] - \epsilon) \lVert u\rVert^2  
       & \overset{\eqref{eq:proof_temple_2}}{=}& \alpha^2  h[\psi] +2 \alpha\, h[\psi, v] +h[v]-h[\psi] \lVert u \rVert^2 +\epsilon \lVert u \rVert^2\\
           & \overset{\eqref{eq:proof_temple_1}}{=}  & \alpha^2  h[\psi] +2 \alpha\, h[\psi, v] +h[v]- \alpha^2 h[\psi]  - h[\psi] \lVert v\rVert ^2 + \epsilon \alpha^2 + \epsilon \lVert v \rVert^2 \\  
        & =  &  2 \alpha\, h[\psi, v] +h[v] - h[\psi] \lVert v\rVert ^2 + \epsilon \alpha^2 + \epsilon \lVert v \rVert^2 \\  
            & \geq  &   (h[v] - h[\psi] \lVert v\rVert^2) + 2 \alpha h[\psi, v] + \frac{\lvert h(\psi,v) \rvert^2}{h[v] - h[\psi] \lVert v\rVert^2} \alpha^2 + \epsilon \lVert v \rVert^2
          \\
            &=& \left(\sqrt{h[v] - h[\psi] \lVert v\rVert^2}+ \frac{\alpha \lvert h(\psi,v) \rvert}{\sqrt{h[v] - h[\psi] \lVert v\rVert^2}} \right)^2+\epsilon \lVert v \rVert^2 \geq 0.
    \end{array}
\end{equation}
Therefore,
\begin{equation}
\label{eq:proof_temple_4}
    \frac{h[u]}{\lVert u \rVert^2}
    \geq
    h[\psi] - \epsilon \qquad  \text{for all }\ 0 \neq u \in \mathcal{D}(h)\,.
\end{equation}
By taking the supremum over all nonzero $u \in \mathcal{D}(h)$ in \eqref{eq:proof_temple_4} and using the min-max principle, we arrive at \eqref{eq:temple_inequality_forms}. 
\end{proof}

\section{Initial Scale Estimate}
\label{sec:Initial Scale Estimate}

Next, we use the new quadratic-form version of Temple’s inequality (Theorem \ref{thm:Temple_form}) to infer an Initial Scale Estimate which -- roughly speaking -- states that on $\Gamma_L$ with high probability, the lowest eigenvalue of $H_{\omega,L}$ is lifted by an unusually large (as a function of $L$) amount.
We first deduce the crucial lower bound on the first eigenvalue (Lemma \ref{lem:lemma_for_initial_scale}), which allows us to get the eigenvalue lifting estimate (Theorem \ref{thm:ev_lifting}). Finally, combining this eigenvalue lifting estimate with a suitable Neumann splitting argument, we obtain the desired Initial Scale Estimate (Theorem \ref{thm:ISE}).

\begin{lemma}
\label{lem:lemma_for_initial_scale}
    %Let $\psi$ be the first normalised eigenfunction of $H_{0,L}$ with either Dirichlet or Neumann boundary conditions at the top of the strip.
    Let us define $\eta_j := \min\{\omega_j,\kappa\,L^{-2}\}$, where $\kappa>0$ is a sufficiently small constant depending only on $h$. Then there exists a constant $C > 0$, depending only on $h$, such that for all sufficiently large $L \in \N$ we have
    \begin{equation} \label{eq:lemma application of Temple inq}
    E_1(H_{\omega,L})
    \geq
    \inf \sigma(H_{0,L})
    +
    \frac{C}{L^d}
    \sum_{j \in \Z^d \cap [0,L)^d}
    \eta_j\,.
      \end{equation}
\end{lemma}

\begin{remark}
\label{rem:remark_kappa_smaller}
    Observe that one can always make the constant $\kappa$ in Lemma~\ref{lem:lemma_for_initial_scale} smaller if required, as the proof below shows.
\end{remark}

\begin{proof}
To start with, let us assume we have imposed Dirichlet boundary conditions at the top of the strip.

Let $\phi_{0,0}^{\mathrm{Dir}}=:\phi$ be the first normalised eigenfunction of $H_{0,L}$ and let $v\in \mathcal{D}(\mathcal{H}_{\eta,L})$, $v\perp \phi$.
Since the goal is to apply the modified Temple's inequality \eqref{eq:temple_inequality_forms} to the pair $(\phi,v)$, we need to show that the assumption of Theorem~\ref{thm:Temple_form} is satisfied, namely, that
\begin{equation}
\label{eq:proof_lemma_for_initial_scale_1}
\mathcal{H}_{\eta,L}[v]
    -
    \mathcal{H}_{\eta,L}[\phi]
    \|v\|^2 > 0\,.
\end{equation}
For $L$ sufficiently large when compared to $h$, the min-max principle gives us
\begin{equation}
\label{eq:proof_lemma_for_initial_scale_2}
    \mathcal{H}_{0,L}[v]
    \geq
    E_2(H_{0,L}) \|v\|^2
    =
    \left(E_1(H_{0,L})
    +
    \pi^2 L^{-2}\right)
    \|v\|^2.
\end{equation}
Furthermore, recalling \eqref{eq:intro-finite-form}, we have
\begin{equation}
\label{eq:proof_lemma_for_initial_scale_3}
    \mathcal{H}_{\eta,L}[\phi]
    =
    E_1(H_{0,L})
    +
    \frac{\tau}{L^d}
    \sum_{j \in \Z^d \cap [0,L)^d}
    \eta_j\,,
\end{equation}
where $\tau:=L^d\,\|\phi(\,\cdot\,,0)\|_{L^{\infty}([0,L)^d)}^2$. Observe that $\tau$ is independent of $L$, and is determined by our choice of boundary conditions\footnote{The constant $\tau$ can, in principle, be written down explicitly as a function of $h$.}.

Since 
\begin{equation}
\label{eq:proof_lemma_for_initial_scale_4}
\mathcal{H}_{\omega,L}\ge \mathcal{H}_{\eta,L}\ge \mathcal{H}_{0,L}
\end{equation}
and $-\eta_j\ge - \kappa L^{-2}$, formulae~\eqref{eq:proof_lemma_for_initial_scale_2} and~\eqref{eq:proof_lemma_for_initial_scale_3} imply
    \begin{equation}
    \label{eq:lower_bound_h_minus_h}
    \mathcal{H}_{\eta,L}[v]
    -
    \mathcal{H}_{\eta,L}[\phi]
    \lVert v \rVert^2
    \geq
    \left(
    \pi^2
    -
    \tau\kappa
    \right) L^{-2} \|v\|^2\,.
    \end{equation}
If
\begin{equation}
\label{eq:proof_lemma_for_initial_scale_5}
\kappa< \frac{\pi^2}{\tau}\,,
\end{equation}
the inequality \eqref{eq:proof_lemma_for_initial_scale_1} is then satisfied and Theorem~\ref{thm:Temple_form} gives us
\begin{equation}
\label{eq:proof_lemma_for_initial_scale_6}
    E_1(H_{\omega,L})
    \geq
    \inf \sigma(H_{0,L})
    +
    \frac{\tau}{L^d}
    \sum_{j \in \Z^d \cap [0,L)^d}
    \eta_j
    -
    \underbrace{\sup_{\substack{0 \neq v \in \mathcal{D}(h),\\ v \perp \phi}}
    \frac{\lvert \mathcal{H}_{\eta,L}(\phi,v) \rvert^2}{\mathcal{H}_{\eta,L}[v] - \mathcal{H}_{\eta,L}[\phi] \lVert v\rVert^2}}_{=: (A)}.
\end{equation}
    By comparing \eqref{eq:proof_lemma_for_initial_scale_6} with \eqref{eq:lemma application of Temple inq}, one sees that the task at hand is to estimate the quantity (A) in \eqref{eq:proof_lemma_for_initial_scale_6} from below.

For this purpose, let us start by estimating
\begin{align*}
    \mathcal{H}_{\eta,L}(\phi, v)
    =
    \mathcal{H}_{0,L}(\phi,v)
    +
    \int_{\{y=0\}} \eta(x) \phi(x,0) v(x,0) \mathrm{d}x
    =
    \int_{\{y=0\}} \eta(x) \phi(x,0) v(x,0) \,\mathrm{d}x\,,
\end{align*}
where $\mathcal{H}_{0,L}(\phi,v) = 0$ because $\phi$ and $v$ belong to different spectral subspaces of $H_{0,L}$, and $\eta(x)$ denotes the function which is equal to $\eta_j$ on the appropriate part of the lower boundary.

By applying Cauchy-Schwarz, we obtain
\begin{equation}
\label{eq:proof_lemma_for_initial_scale_7}
    \begin{aligned}
    \left\lvert 
    \int_{\{y=0\}} \eta(x) \,\phi(x,0) \,v(x,0) \,\mathrm{d}x
    \right\rvert^2
    &\leq
    \left(
    \int_{\{y=0\}} \eta(x)\, \phi(x,0)^2 \,\mathrm{d}x
\right)
   \left(
    \int_{\{y=0\}} \eta(x)\, v(x,0)^2 \,\mathrm{d}x
       \right)
    \\
    &=
    \left(\frac{\tau}{L^d}
    \sum_{j \in \Z^d \cap [0,L)^d}
    \eta_j
    \right)
    \left( \int_{\{y=0\}} \eta(x) \,v(x,0)^2\, \mathrm{d}x \right).
    \end{aligned}
\end{equation}

Now, since $v(x,h) = 0$, we have
\begin{equation} 
\label{eq:proof_lemma_for_initial_scale_8}
    v(x,0) = - \int_0^h \partial_y v(x,y)\, \mathrm{d} y
\end{equation}
from which, using  $\eta_j\le \kappa\,L^{-2}$, we obtain
\begin{multline}
\label{eq:proof_lemma_for_initial_scale_9}
 \int_{\{y=0\}} \eta(x) \,v(x,0)^2\, \mathrm{d}x
    \le
    \frac{\kappa}{L^2}\int_{(0,L)^d} \left( \int_0^h \partial_y v(x,y) \,\mathrm{d} y \right)^2 \mathrm{d} x
    \\
    \leq
    \frac{\kappa\,h}{L^2} \int_{\Gamma_L} \lvert \nabla v(x,y) \rvert^2 \,\mathrm{d} x\, \mathrm{d} y
    =
    \frac{\kappa\,h}{L^2}  \, \mathcal{H}_{0,L}[v]\,.
\end{multline}
In the second step in \eqref{eq:proof_lemma_for_initial_scale_9} we used Jensen's inequality to pull the square into the integral --- hence the factor $h$ coming from the height of the strip.

Formulae \eqref{eq:proof_lemma_for_initial_scale_7} and \eqref{eq:proof_lemma_for_initial_scale_9}
imply
\begin{equation}
\label{eq:proof_lemma_for_initial_scale_10}
(A)
    \le
    \frac{\tau\,\kappa\,h}{L^{d+2}}
    \left(
    \sum_{j \in \Z^d \cap [0,L)^d}
    \eta_j
    \right)
    \frac{\mathcal{H}_{0,L}[v]}
    {\mathcal{H}_{\eta,L}[v] - \mathcal{H}_{\eta,L}[\phi] \lVert v\rVert^2}\,.
\end{equation}
Using \eqref{eq:proof_lemma_for_initial_scale_4} and
\eqref{eq:proof_lemma_for_initial_scale_2} in turn, we can estimate
\begin{equation}
\label{eq:proof_lemma_for_initial_scale_11}
    \mathcal{H}_{\eta,L}[v]
    -
    \mathcal{H}_{\eta,L}[\phi] \lVert v \rVert^2
    \geq
    \mathcal{H}_{0,L}[v]
    -
    \mathcal{H}_{\eta,L}[\phi] \lVert v \rVert^2
    \geq
    \left(1 - \frac{\mathcal{H}_{\eta,L}[\phi]}{E_2(H_{0,L})} \right) 
    \mathcal{H}_{0,L}[v]\,.
\end{equation}
Substituting \eqref{eq:proof_lemma_for_initial_scale_11} into \eqref{eq:proof_lemma_for_initial_scale_10} we obtain
\begin{equation}
\label{eq:proof_lemma_for_initial_scale_12}
(A)
    \le
    \frac{\tau\,\kappa\,h}{L^{d+2}}
    \left(
    \sum_{j \in \Z^d \cap [0,L)^d}
    \eta_j
    \right)
    \frac{E_2(H_{0,L})}{E_2(H_{0,L}) - \mathcal{H}_{\eta,L}[\phi]}
    \,.
\end{equation}
Recalling \eqref{eq:proof_lemma_for_initial_scale_2} and \eqref{eq:proof_lemma_for_initial_scale_4}, it is not hard to see that both the numerator and the denominator of the last factor in the RHS of \eqref{eq:proof_lemma_for_initial_scale_12} are of order $L^{-2}$, so that the whole fraction is bounded above by a constant $c>0$ which can be determined explicitly as a function of $h$.

All in all, by combining \eqref{eq:proof_lemma_for_initial_scale_12} and \eqref{eq:proof_lemma_for_initial_scale_6} and estimating $L^{-2}\le1$, we arrive at
\begin{equation}
\label{eq:proof_lemma_for_initial_scale_13}
    E_1(H_{\omega,L})
    \geq
    \inf \sigma(H_{0,L})
    +
   \frac{\tau(1-c\,\kappa\,h)}{L^d}
    \sum_{j \in \Z^d \cap [0,L)^d}
    \eta_j\,.
\end{equation}
Upon choosing (recall \eqref{eq:proof_lemma_for_initial_scale_5})
\begin{equation}
    \kappa<\min\left\{\frac1{ch},\frac{\pi^2}{\tau}\right\}\,,
\end{equation}
formula \eqref{eq:proof_lemma_for_initial_scale_13} implies \eqref{eq:lemma application of Temple inq} with $C=\tau(1-c\,\kappa\,h)$.

\

Next, let us assume that we have Neumann boundary conditions at the top of the strip. The proof proceeds analogously, except for the following.

Formula~\eqref{eq:proof_lemma_for_initial_scale_8} is to be replaced with
\[
    v(x,t)
    =
    v(x,0) + \int_0^t \partial_y v(x,y) \,\mathrm{d} y
\]
which, integrating in the variable $t$ from $0$ to $h$, implies
\begin{equation}
\label{eq:proof_lemma_for_initial_scale_14}
    h\, \lvert v(x,0) \rvert
    \leq
    \left|
    \int_0^h v(x,t)\, \mathrm{d} t
    \right|
    +
    \left|
    \int_0^h
    \int_0^t
    \partial_y v(x,y) \,
    \mathrm{d} y \,
    \mathrm{d} t
    \right|.
\end{equation}
Let us observe that, by using Jensen's inequality twice, one can estimate the square of second term in the RHS of \eqref{eq:proof_lemma_for_initial_scale_14} as follows:
\begin{multline}
\label{eq:proof_lemma_for_initial_scale_15}
   2 \left|
    \int_0^h
    \int_0^t
    \partial_y v(x,y) 
    \mathrm{d} y\,
    \mathrm{d} t
    \right|^2
    \le
      2 h
    \int_0^h
    \left|\int_0^t
    \partial_y v(x,y) 
    \mathrm{d} y
        \right|^2
    \mathrm{d} t
\\
\le     2 h
    \int_0^h
    t
    \int_0^t
    \left|\partial_y v(x,y)        \right|^2
    \mathrm{d} y\,
    \mathrm{d} t
    \le     2 h
    \left(\int_0^h
    \left|\partial_y v(x,y)        \right|^2
    \mathrm{d} y\right)
    \int_0^h
    t\,   \mathrm{d} t
    \\
    \le     h^3
    \int_0^h
    \left|\partial_y v(x,y)        \right|^2
    \mathrm{d} y\,.
\end{multline}
Therefore, upon taking the square of \eqref{eq:proof_lemma_for_initial_scale_14}, using Young's inequality and \eqref{eq:proof_lemma_for_initial_scale_15}, and integrating in $x$ over $[0,L)^d$, one arrives at
\[
    \int_{(0,L)^d}
    \lvert v(x,0) \rvert^2\,
    \mathrm{d} x
    \leq
    \frac{2}{h}
    \lVert v \rVert_{L^2(\Gamma_L)}^2
    +
    h\,
    \mathcal{H}_{0,L}[v]\,.
\]
Therefore, in the Neumann case, \eqref{eq:proof_lemma_for_initial_scale_10} becomes
\begin{equation}
\label{eq:proof_lemma_for_initial_scale_17}
(A)
    \le
    \max\{2h^{-1},h\}
    \frac{\tau\,\kappa}{L^{d+2}}
    \left(
    \sum_{j \in \Z^d \cap [0,L)^d}
    \eta_j
    \right)
    \frac{\mathcal{H}_{0,L}[v]+\|v\|^2}
    {\mathcal{H}_{\eta,L}[v] - \mathcal{H}_{\eta,L}[\phi] \lVert v\rVert^2}\,,
\end{equation}
so that \eqref{eq:proof_lemma_for_initial_scale_12} in turn now reads
\begin{equation}
\label{eq:proof_lemma_for_initial_scale_18}
(A)
    \le
    \max\{2h^{-1},h\}
    \frac{\tau\,\kappa}{L^{d+2}}
    \left(
    \sum_{j \in \Z^d \cap [0,L)^d}
    \eta_j
    \right)
    \frac{E_2(H_{0,L})+1}{E_2(H_{0,L}) - \mathcal{H}_{\eta,L}[\phi]}
    \,.
\end{equation}
Arguing as above, one can estimate
\[
\frac{E_2(H_{0,L})+1}{E_2(H_{0,L}) - \mathcal{H}_{\eta,L}[\phi]}\le c \,L^2
\]
(with a different constant $c$, once again computable explicitly --- note the worse estimate in terms of powers of $L$ in the Neumann case). Thus, substituting the latter inequality into \eqref{eq:proof_lemma_for_initial_scale_18} and recalling \eqref{eq:proof_lemma_for_initial_scale_6}, it is not hard to see that for
\begin{equation}
\label{eq:proof_lemma_for_initial_scale_19}
\kappa<\min\left\{\frac1{c\max\{2h^{-1},h\}},\frac{\pi^2}{\tau}\right\}
\end{equation}
one obtains the claim.
\end{proof}

\begin{theorem}
\label{thm:ev_lifting}
    For all sufficiently large $L \in \N$ and sufficiently small \footnote{Sufficiently small $c$ here means $c< C \kappa (1-\PP\{\omega_j<\gamma\})$, where $\gamma>0$ is a small number, and $C$ and $\kappa$ are the constants from Lemma~\ref{lem:lemma_for_initial_scale}. Sufficiently large $L$ means $L>\sqrt{\kappa/\gamma}$.} $c>0$, there exists $\widetilde C>0$ for which one has
 \begin{equation}
    \label{eq:theorem_ISE }
    \mathbb{P}\left\{\inf \sigma (H_{\omega, L})<\inf\sigma(H_{0,L})+c\,L^{-2}\right\} \leq \mathrm{e}^{-\widetilde C\, L^d}\,.
\end{equation}
\end{theorem}

\begin{proof} 
In order to prove \eqref{eq:theorem_ISE } we will follow a standard strategy, see, e.g., \cite{Kirsch-07}, adjusted to our setting.
We will carry out the proof of the theorem in the case of Neumann boundary conditions imposed at the top of the strip; the Dirichlet case proceeds analogously.

\

Lemma~\ref{lem:lemma_for_initial_scale} gives us
    \begin{equation} 
    \label{eq:proof_ISE_1 }
    E_1(H_{\omega,L})
    \geq
    \frac{C}{L^d}
    \sum_{j \in \Z^d \cap [0,L)^d}
    \eta_j\,.
      \end{equation}
Formula~\eqref{eq:proof_ISE_1 } implies
\begin{equation}\label{inq for large deviation Neumann case }
\begin{array}{ccl}
 \PP\{E_1(H_{\omega,L})<c   L^{-2}\}&\leq &
 \PP\left \{ \dfrac{1}{L^d}\sum_{j \in \Z^d \cap [0,L)^d}\eta_j<\dfrac{c   L^{-2}}{C}\right \} \\ &\leq & \PP \left \{
         \# \{j \; | \; \eta_j < \kappa\,L^{-2}\} \geq \left(1- \dfrac{c}{C\,\kappa}\right)
      L^d \right\},
      \end{array}
\end{equation}
for $c< C \kappa$.
What we would like to do at this point is to apply a large-deviation argument to \eqref{inq for large deviation Neumann case }. The trouble is that $\eta_j$ depends on the variable $L$. To circumvent this problem, we argue as follows.

Firstly, we observe that, since the probability density is bounded, continuous, and with $0$ in its support, there exists $\gamma>0$ such that $q:=\PP\{\omega_j<\gamma\}<1$\,. We thus introduce the independent, identically distributed random variables
\begin{equation}
    \xi_j:=\begin{cases}
    {1 \qquad \text{if } \omega_j<\gamma  \,,}\\ 0 \qquad \text{if } \omega_j\ge\gamma \,.
    \end{cases}
\end{equation}
Of course, $\E(\xi)=q$. The advantage of switching from $\eta$ to $\xi$ is that the latter no longer depends on $L$.

Then, provided $L$ is sufficiently large, one has $\gamma>\kappa\,L^{-2}$, and \eqref{inq for large deviation Neumann case } implies

\begin{equation}
    \label{eq:proof_ISE_6 }
    \begin{array}{ccl}
    \displaystyle\PP\left\{\frac{1}{L^d}\sum_{j \in \Z^d \cap [0,L)^d}\eta_j<\frac{cL^{-2}}{C}\right \}  
         & \leq &\displaystyle\PP \left \{ 
         \# \{j \; | \; \eta_j < \gamma\} \geq \left(1-\frac{c}{C\,\kappa}\right)
      L^d \right \}\\
         & \leq &\displaystyle\PP \left\{ \frac{1}{L^d}\sum_{j \in \Z^d \cap [0,L)^d} \xi_j \geq \left(1-\frac{c}{C\,\kappa}\right)\right\}.
    \end{array}
\end{equation}
Upon making $c$ smaller, one can ensure that $0<q<1-\frac{c}{C\,\kappa}<1$. By applying \cite[Theorem~1]{Hoeffding1963} to \eqref{eq:proof_ISE_6 } one arrives at the estimate
\begin{equation}
    \PP\{E_1(H_{\omega,L})<cL^{-2}\}\le \mathrm{e}^{-\widetilde{C} \,L^d}
\end{equation}
for some $\widetilde{C}>0$.
\end{proof}

\begin{theorem}
\label{thm:ISE}
    For all sufficiently large $L \in \N$ and sufficiently small $C_1>0$, there exists $C_2>0$ for which one has

 \begin{equation}
    \label{eq:theorem_ISE}
    \mathbb{P}\left\{\inf \sigma (H_{\omega, L})<\inf\sigma(H_{0,L})+C_1L^{-1/2}\right\} \leq L^d \mathrm{e}^{- C_2 \, L^{d/4}}.
\end{equation}
In particular, for every $C_3 > 0$ and sufficiently large $L$, we have
 \begin{equation}
    \mathbb{P}\left\{\inf \sigma (H_{\omega, L}) \geq \inf\sigma(H_{0,L})+C_1L^{-1/2}\right\} > 
    1 - L^{- C_3}.
\end{equation}

\end{theorem}

\begin{proof}
For $l \ll L$, we split the strip $\Gamma_L$ into $\lceil\frac{L^d}{l^d}\rceil$ many disjoint strips $\Gamma_{t,l}$, labeled by $t=(k_1\,l,...,k_d\,l)\in \R^d$,  $0 \leq k_j < \frac{L}{l}$, $k_j \in \Z$. Each new strip $\Gamma_{t,l}$ will inherit the boundary conditions from $\Gamma_L$ on 
 $\partial \Gamma_{t,l}\cap\{y=0\}$ and  $\partial \Gamma_{t,l}\cap\{y=h\}$, and we impose Neumann boundary conditions on the vertical sides of $\partial \Gamma_{t,l}$ and can be chosen to have integer side lengths between $l/2$ and $3l/2$.
Clearly, we have
\begin{equation} \label{inq1}
     \inf (\sigma (H_{\omega, L})) \geq \min_{\Gamma_{t,l}}   \inf (\sigma (H_{\omega, l})) \,.
\end{equation}
By Theorem \ref{thm:ISE} we know that for sufficiently small $c>0$ there exists $\widetilde C>0$ such that
    \begin{equation} \label{inq2}
    \mathbb{P}\{ \inf (\sigma (H_{\omega, l})) <  \inf\sigma(H_{0,l})+c\,l^{-2} \} \leq \mathrm{e}^{-\widetilde C\,l^d}.
\end{equation}
Combining \eqref{inq1} and \eqref{inq2} we obtain
\begin{equation}
    \begin{array}{ll}
         \mathbb{P}\{ \inf (\sigma (H_{\omega, L})) <\inf\sigma(H_{0,L})+c\,l^{-2}  \} & \leq   \mathbb{P}\{  \min_{\Gamma_{t,l}}   \inf (\sigma (H_{\omega, l})) < \inf\sigma(H_{0,L})+  c\,l^{-2}\}  \\
         & =  \mathbb{P}\{    \inf (\sigma (H_{\omega, l})) <  \inf\sigma(H_{0,L})+ c\,l^{-2} \quad \text{for some }  \Gamma_{t,l}\}  \\
          & \leq  \lceil\frac{L}{l}\rceil^d \; \mathbb{P}\{    \inf (\sigma (H_{\omega, l})) < \inf\sigma(H_{0,L})+  c\,l^{-2}\}  \\
           & \leq \lceil\frac{L}{l}\rceil^d\, \mathrm{e}^{-\tilde{C} \,l^d}.
    \end{array}
\end{equation}
In the last step we used the fact that $\inf\sigma(H_{0,L})=\inf\sigma(H_{0,l})$, as one can see from the explicit formulae for the eigenvalues.

% Now we choose  $L=c'l^4$, where $c'>0$ is a constant that satisfies $c'\geq \frac{C_1^2}{c^2}$ so that we have $cl^{-2}>C_1L^{-1/2}$.
% Then, for $L$ sufficiently large we obtain
% \begin{equation}
% \begin{array}{ccl}
%     \mathbb{P}\{ \inf (\sigma (H_{\omega, L})) <\inf\sigma(H_{0,L})+C_1L^{-1/2}\} \leq & L^d e^{-C_2\,L^{d/4}}.
%   \end{array}
% \end{equation}
% {\color{teal}Making the constants more explicit:

Now we choose  $L=c'l^4$, where $c'>0$ is a constant. We obtain
\begin{equation}
    \mathbb{P}\{ \inf (\sigma (H_{\omega, L})) <\inf\sigma(H_{0,L})+c (c')^{1/2 }L^{-1/2}\} \leq (c')^{\frac{d}{4}}\, L^{\frac{3d}{4}} \, \mathrm{e}^{-\tilde C (c')^{-\frac{d}{4}}\,L^{\frac{d}{4}}}\,,
\end{equation}
which in turn yields the claim.
\end{proof}

\section{Multi-scale analysis and localization}
\label{sec:multiscale_analysis}

In this section we prove our main Theorem~\ref{thm:localization_introduction} (Anderson localization) via the multi-scale analysis.
The two main ingredients are the Wegner estimate, which was proved in Section~\ref{sec:Wegner}, and the Initial Scale estimate, which was proved in Section~\ref{sec:Initial Scale Estimate}.

We resort to the multi-scale analysis strategy developed in \cite{Stollmann2001}, which has the advantage that it is directly applicable to our particular geometry where the domain is finite in one direction, as explicitly discussed in~\cite[Remark p. 90]{Stollmann2001}. See also~\cite{KleespiesStollmann2000}, where this framework is applied to a randomly deformed waveguide.

%\begin{theorem}[Anderson localization]\label{thm:localization}
    %There exists $\delta>0$, depending only on $h$, the law of the $\omega_j$, and the choice of Dirichlet or Neumann boundary conditions on the top of the strip, such that $\PP-a.s.$ the spectrum of $H_\omega$ is pure point in $I_0=[E_0, E_0+\delta ]$. Moreover, for every $E\in I_0$, any eigenfunction associated to $E$ decays exponentially almost surely.
%\end{theorem}

To apply the multi-scale analysis scheme developed in \cite{Stollmann2001} to our model, one needs to check the following properties:
% The proof of this theorem follows from the multi-scale analysis presented in \cite{Stollmann2001}, where one needs to check the following properties:
\begin{itemize}
\item The \emph{Wegner estimate}: there exist $\alpha>0$ and $C>0 $ such that for all intervals $I\subset [E_0, E_0+1]$ and all $\Gamma_L$ ($L$ being sufficiently large) we have
\[
 \PP\{ \sigma(H_{\omega,L})\cap I \neq \emptyset  \} \leq C \lvert I \rvert ^\alpha \lvert\Gamma_L\rvert .
\]
This is the statement of Theorem \ref{thm:Wegner} with $\alpha=\zeta$.

\item The \emph{Initial Scale estimate}: there exist $\beta \in(0,1)$ and $\xi>0$ such that for all $\Gamma_L$ ($L$ being sufficiently large) we have
\[
\PP\{ E_1(H_{\omega,L})\leq E_0+L^{\beta-1} \} \leq L^{-\xi}.
\]
This is the statement of Theorem \ref{thm:ISE} with $\beta=\frac{1}{2} $.

\item \emph{Eigenfunction Decay Inequality}:
Given $L>2$, we define $\Gamma_L^{\inn}$ to be the inner box of side length $\frac{L}{3}$ and $\Gamma^{\out}_L$ to be the outer boundary strip of width $2$, see Fig.~\ref{inner_outer_slabs},
% Let $\Gamma^{\inn}:= \Gamma_{\frac{l}{3}}(i)$, $\Gamma^{\out}=\Gamma_l(i)\backslash \Gamma_{l-2}(i)$ 
and denote by $\chi_{\Gamma_L}^{\inn}$ and $\chi_{\Gamma_L}^{\out}$ the characteristic functions of $\Gamma_L^{\inn}$ and $\Gamma_L^{\out}$, respectively. Then, there is a constant $C=C(h)$ such that for every $\omega\in [0,\omega_+]^{\Z^d}$ and every generalised eigenfunction $u$ of $H_\omega$ to $E \in [E_0, E_0+1 ]$ we have
    \[
    \lVert \chi_{\Gamma_L}^{\inn}u \rVert \leq C \lVert \chi_{\Gamma_L}^{\out} R_{\Gamma_L}(E)\chi_{\Gamma_L}^{\inn}\rVert  \lVert \chi_{\Gamma_L}^{\out}u \rVert .
    \]
    
\begin{figure}[ht]
\centering

\begin{tikzpicture}[scale=.4]

\def\L{30}   
\def\h{4}

% \Gamma_L^\inn
\draw[pattern = north east lines, dashed]  (\L/3,0) rectangle (2*\L/3,\h);

% \Gamma_L^\out
\draw[fill = black!40, dashed]  (0,0) rectangle (2,\h);
\draw[fill = black!40, dashed]  (\L-2,0) rectangle (\L,\h);

% \Gamma_L
\draw[very thick] (0,0) rectangle (\L,\h);

 \node at (-.5,\h) {$h$};
 \node at (\L,-.75) {$L$};
 \node at (-.5,-.75) {$0$};

\begin{scope}[xshift = 31cm]

    \draw[very thick] (0,2.5) rectangle (3,3.5);
    \draw[anchor = west] (3.25,3) node {$\Gamma_L$};    
    
    \fill[pattern = north east lines] (0,1.25) rectangle (3,2.25);
       \draw[anchor = west] (3.25,1.75) node {$\Gamma_L^{\inn}$};  

    \fill[black!40] (0,0) rectangle (3,1);
      \draw[anchor = west] (3.25,0.5) node {$\Gamma_L^{\out}$};
    
\end{scope}

\end{tikzpicture}

\caption{This figure shows $\Gamma_L$ (the strip of length $L$ and height $h$), $\Gamma_L^{\inn}$ (dashed lines) and $\Gamma_L^{\out}$ (grey) in dimension $2$, that is $d = 1$.}
\label{inner_outer_slabs}
\end{figure}
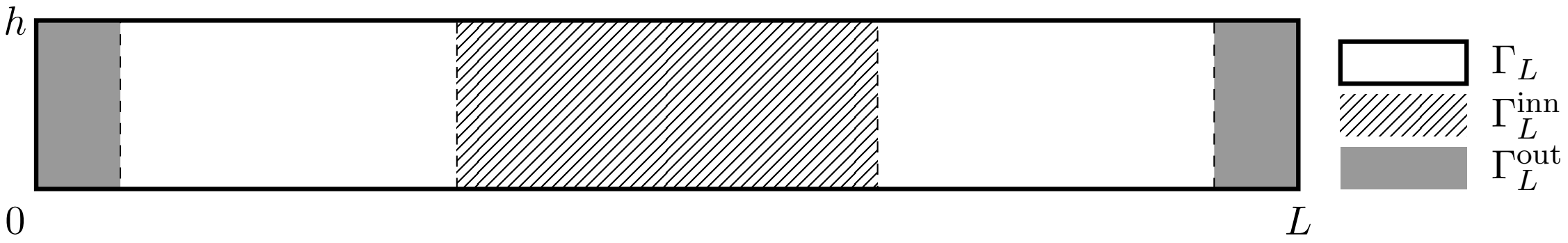

\item  \emph{A Geometric Resolvent inequality} relating $R_{\Gamma_{L_1}}(E)$ to $R_{\Gamma_{L_2,k}}(E)$ for different slabs $\Gamma_{L_1}$ and $\Gamma_{L_2,k}$ of the following form: 
There exists $C$ such that for slabs $\Gamma_{L_2,k}\subset \Gamma_{L_1}$, $A\subset \Gamma_{L_2,k}^{\inn}$,   $B\subset \Gamma_{L_1}\backslash  \Gamma_{L_2,k}$ and $E\in[E_0, E_0+1]$ one has
\[
 \lVert \chi_B R_{\Gamma_{L_1}}(E)\chi_A\rVert  \leq C \lVert \chi_B R_{\Gamma_{L_1}}(E)\chi_{\Gamma_{L_2,k}}^{\out} \rVert \lVert \chi_{\Gamma_{L_2,k}}^{\out} R_{\Gamma_{L_2,k}}(E) \chi_A\rVert.
\]
The eigenfunction decay inequality and the geometric resolvent identity are standard for the operators we consider and can be proved, e.g., as in~\cite[Lemma 26, Lemma 27]{Figotin1996}.

    \item
    A \emph{Weyl-type estimate}:
    % for the number of eigenvalues below a fixed energy; in our
% case, it can be calculated directly.
For each interval $J\subset I_0$, there exists a constant $C$ such that
\begin{equation}\label{Weyl_type_estimate}
 \operatorname{tr} (\chi_J(H_{\omega,L}))\leq C \,|\Gamma_L|.
\end{equation}
Since $H_{\omega,L} \leq -\Delta^D_{L}$, where $-\Delta^D_{L}$ denotes the (negative) Laplacian in $L^2(\Gamma_{L})$ with Dirichlet boundary conditions, then \eqref{Weyl_type_estimate} follows from a straightforward Weyl estimate.

\item \emph{Independence at a distance}.
The restrictions of $H_\omega$ to boxes $\Gamma_{L_1,m}$ and $\Gamma_{L_2,n}$ are independent if $L_1,L_2 \in \N$ and $m,n \in \Z^d$ are such that $\dist (\Gamma_{L_1,m},\Gamma_{L_2,n}) \geq 1$.

This clearly follows from the construction of the boxes $\Gamma_{L,k}$, the definition of $H_\omega$ and the independence of the random variables $(\omega_j)_{j \in \Z^d}$.

\end{itemize}

\begin{remark}
    \label{rem:stronger_forms_of_localization}
    Theorem \ref{thm:localization_introduction} yields exponential localization for our model. 
    % Stronger forms of localization can be deduced from the multi-scale analysis from \cite{Germinet2001}. 
We should like to point out that there exist stronger forms of localization, including \emph{dynamical localization}, which is defined as follows:
there exists $E_+>E_0$ such that for $\PP$-almost every $\omega$ and $\psi \in L^2(\R^d)$ with compact support, we have
\[
 \sup_{t\in \R} \lVert \langle x\rangle^{n/2} \chi_{[E_0,E_+]}(H_\omega) \mathrm{e}^{-itH_\omega} \psi\rVert<\infty \quad \text{for all } n\geq 0,
\]
where $\langle x \rangle = \sqrt{1 + \lvert x \rvert^2}$.
Furthermore, the strongest form of localization,  known as \emph{strong sub-exponential Hilbert-Schmidt-kernel decay}, is defined as follows:
there exists $E_+>E_0$ such that for all $\zeta\in(0,1)$ one has 
\[
 \E \left [ \sup_{\lVert f\rVert_\infty \leq 1} \lVert \chi_{\Lambda_1(x)}\chi_{[E_0,E_+]}(H_\omega) f(H_\omega)\chi_{\Lambda_1(y)}\rVert^2_{\mathrm{HS}} \right ]\leq C_\zeta \mathrm{e}^{-|x-y|^\zeta} 
\]
for some constant $C_\zeta>0$ and all $x,y \in \Z^d$, where the supremum is taken over all Borel measurable functions and $\lVert \,\cdot\, \rVert_{\mathrm{HS}}$ refers to the Hilbert-Schmidt norm.

These stronger forms of localization may be proved by means of appropriate refinements of the multiscale analysis, see, e.g., the bootstrap multiscale analysis developed in~\cite{Germinet2001}.
The adaptation to our setting $\R^d \times [0,h]$, formulated in the full space $\R^d$ in~\cite{Germinet2001}, whilst relatively straightforward --- see the discussion in the introduction of~\cite{Borisov2010} --- would require a lengthy, careful examination of all constants in~\cite{Germinet2001}. 
Therefore, in order not to overburden the exposition in this paper at the potential expense of clarity, we refrain from formulating stronger forms of localization as theorems here.

\end{remark}

\section{Proof of Lifshitz tails}\label{sec:proof of Lifshitz}
This section is concerned with the proof of Theorem \ref{Lifshitz}. We shall do this in two steps: we first prove a sharp lower bound (Lemma~\ref{thm:lower-bound}), and we then prove a sharp upper bound (Lemma~\ref{thm:upper}). Theorem~\ref{Lifshitz} is then a straightforward consequence of the two lemmas.

\subsection{The lower bound}

Let us start by establishing a lower Lifshitz bound at the spectral edge $E_0$
identified in Lemma~\ref{lem:almost sure spectra}.

\begin{lemma}\label{thm:lower-bound}
	Under Assumption \ref{ass:tail} we have
	\begin{equation}
		\liminf_{\varepsilon\to 0^+}
		\frac{\log|\log N(E_0+\varepsilon)|}{\log\varepsilon}
		\geq-\frac d2.
		\label{eq:lower-lifshitz-bound}
	\end{equation}
\end{lemma}

\begin{proof}
	Let $H_{\omega,L}^D$ be the restriction of
	$H_\omega^{\operatorname{Dir}}$ to $\Gamma_L=(0,L)^d\times [0,h]$
	with Dirichlet conditions on the lateral boundary, and let us denote the corresponding
	quadratic form by $\mathcal H_{\omega,L}^D$. Writing $n_L^D(E)$
	for the number of eigenvalues $H_{\omega,L}^D$ strictly below $E$, counted with
	multiplicity, Dirichlet bracketing yields \cite{Kirsch-07}, at continuity points of $N$, the estimate
	\begin{equation}
		N(E)\geq\limsup_{L\to\infty}\frac{1}{L^d}\E[n_L^D(E)]\,.
		\label{eq:dirichlet-bracketing}
	\end{equation}
	
	For $\ell\in\N^*$, let $Q_{\ell,\beta}$ be a cube of side length
	$\ell$, with lower corner $\beta$, formed by $\ell^d$ unit cells
	$Q_{j}$ and contained in $(0,L)^d$. Its normalised Dirichlet
	ground state is given by
	\[
	\psi_{\ell,\beta}(x)=\left(\frac2\ell\right)^{d/2}
	\prod_{m=1}^d\sin\left(\frac{\pi(x_m-\beta_m)}{\ell}\right).
	\]
	Let $\phi_0$ be the normalised transverse ground state,
    \begin{equation*}
            \label{eq:first_transverse_eigenfn}
		\phi_0(y)
		=
		\sqrt{\frac{2}{h}}
		\cos\left(\frac{\pi y}{2h}\right).
        \end{equation*}
    Define
	\[
	u_{\ell,\beta}(x,y):=\psi_{\ell,\beta}(x)\,\phi_0(y)
	\]
	in $Q_{\ell,\beta}\times(0,h)$, extended by zero to $\Gamma_L$.
	Then $u_{\ell,\beta}\in\mathcal D(\mathcal H_{\omega,L}^D)$
	and $\|u_{\ell,\beta}\|_{L^2(\Gamma_L)}=1$. Since
	$\|\phi_0'\|_{L^2(0,h)}^2=E_0$ and $|\phi_0(0)|^2=2/h$, we have 
	\begin{equation}
		\mathcal H_{\omega,L}^D[u_{\ell,\beta},u_{\ell,\beta}]
		=E_0+\frac{d\,\pi^2}{\ell^2}
		+\frac2h
        \sum_{j\in \beta + [0,l)^d\cap \Z^d}\omega_j
        \int_{Q_{j}} 
        |\psi_{\ell,\beta}(x)|^2\,\mathrm{d}x,    
		\label{eq:rayleigh-robin}
	\end{equation}
	
	For $t>0$, set
	\[
	B_{\ell,\beta}(t):=
	\bigcap_{j:\,Q_{j}\subset Q_{\ell,\beta}}\{\omega_j<t\}.
	\]
	On this event, $\omega_j<t$ for the terms appearing in~\ref{eq:rayleigh-robin}.
	Thus,
	\[
	\mathcal H_{\omega,L}^D[u_{\ell,\beta},u_{\ell,\beta}]
	\leq E_0+\frac{d\pi^2}{\ell^2}+\frac{2t}{h}.
	\]
	For $\varepsilon>0$, choose
	\begin{equation}
		\ell_\varepsilon=\left\lceil 2\pi\sqrt{\frac d\varepsilon}\right\rceil,
		\qquad t_\varepsilon=\frac{h\varepsilon}{8}.
		\label{eq:scales}
	\end{equation}
	It follows that in $B_{\ell_\varepsilon,\beta}(t_\varepsilon)$ one has
	\[
	\mathcal H_{\omega,L}^D[u_{\ell_\varepsilon,\beta},
	u_{\ell_\varepsilon,\beta}]
	\leq E_0+\frac\varepsilon2.
	\]
	
	For fixed $\varepsilon$, choose $M_L$ cubes of side length
	$\ell_\varepsilon$, formed by unit cells, with pairwise disjoint interiors
	in $(0,L)^d$, such that $M_L/L^d\to\ell_\varepsilon^{-d}$ as
	$L\to\infty$. Denote their lower corners by $\beta_k$ and set
	$B_k=B_{\ell_\varepsilon,\beta_k}(t_\varepsilon)$.
	The trial functions corresponding to the events $B_k$ that occur
	are mutually orthogonal both in $L^2(\Gamma_L)$ and with respect to
	$\mathcal H_{\omega,L}^D$. Consequently, every vector $u$ in their span
	satisfies
	\[
	\mathcal H_{\omega,L}^D[u,u]
	\leq(E_0+\varepsilon/2)\|u\|^2.
	\]
	Glazman's variational lemma \cite[Lemma 3.2.31]{LMP2023} then
	gives
	\begin{equation}
		n_L^D(E_0+\varepsilon)\geq\sum_{k=1}^{M_L}\mathbf{1}_{B_k}.
		\label{eq:glazman-count}
	\end{equation}
	Since the Robin coefficients are independent and identically distributed,
	\[
	\mathbb{P}(B_k)=p_\varepsilon^{\ell_\varepsilon^d},
	\qquad p_\varepsilon:=\mu([0,t_\varepsilon)).
	\]
	Taking expectations in \eqref{eq:glazman-count} and using
	\eqref{eq:dirichlet-bracketing} and the monotonicity of $N$, we obtain
	\begin{equation}
		N(E_0+\varepsilon)\geq
		\ell_\varepsilon^{-d}p_\varepsilon^{\ell_\varepsilon^d}.
		\label{eq:quantitative-lower}
	\end{equation}
	By comparison with $H_0$ and separation of variables,
	$N(E_0+\varepsilon)\to0$ as $\varepsilon\to0^+$.
	Since $\ell_\varepsilon\sim
	2\pi\sqrt{d}\,\varepsilon^{-1/2}$,
	taking the double logarithm in
	\eqref{eq:quantitative-lower} and using
	Assumption~\ref{ass:tail} we arrive at~\eqref{eq:lower-lifshitz-bound}.
	\end{proof}

\subsection{The upper bound}

\begin{lemma}\label{thm:upper}
	Under Assumption~\ref{ass:tail} we have
	\begin{equation}\label{eq:upperLifshitz}
		\limsup_{E\to 0^+}
		\frac{\log\left|\log N(E_0+\varepsilon)\right|}{\log \varepsilon}
		\leq -\frac d2.
	\end{equation}
\end{lemma}
\begin{proof}
For $\varepsilon>0$ sufficiently small, choose
\[
L=L_\varepsilon:=\left\lfloor\sqrt{\frac{c}{\varepsilon}}\right\rfloor.
\]
Then $L_\varepsilon\to\infty$ as $\varepsilon \to0^+$ and
\[
\varepsilon\le cL_\varepsilon^{-2},
\qquad
L_\varepsilon^d\sim \varepsilon^{-d/2}.
\]
Hence we have the following inclusion of events:
\[
\left\{E_1(H_{\omega,L_\varepsilon})<E_0+\varepsilon\right\}
\subset
\left\{E_1(H_{\omega,L_\varepsilon})<E_0+cL_\varepsilon^{-2}\right\}.
\]
By the initial-scale estimate  (\ref{eq:theorem_ISE}) it follows that
\[
\mathbb P\left\{E_1(H_{\omega,L_\varepsilon})<E_0+\varepsilon\right\}
\le
\exp\!\left(-\widetilde C L_\varepsilon^d\right)
\le
\exp\!\left(-C_1\varepsilon^{-d/2}\right)
\]
for some $C_1>0$ and all sufficiently small $\varepsilon>0$.

Using Neumann bracketing \cite{Kirsch-07}, the integrated density of states satisfies 
\[
N(E_0+\varepsilon)
\le
\frac{1}{L_\varepsilon^d}
\mathbb E\!\left[
\operatorname{Tr}\,\mathbf 1_{(-\infty,E_0+\varepsilon]}
(H_{\omega,L_\varepsilon})
\right].
\]
Since the number of finite-volume eigenvalues below a fixed energy in a
neighborhood of $E_0$ is bounded by $C_2L_\varepsilon^d$, it follows that
\[
N(E_0+\varepsilon)
\le
C_2\,
\mathbb P\left\{E_1(H_{\omega,L_\varepsilon})\le E_0+\varepsilon\right\}.
\]
Therefore,
\[
N(E_0+\varepsilon)
\le
C_2\exp\!\left(-C_1\varepsilon^{-d/2}\right).
\]
Upon decreasing the constant if needed, we obtain, for all sufficiently
small $\varepsilon>0$, that
\begin{equation}
\label{eq:IDS-Lifshitz-upper}
N(E_0+\varepsilon)
\le
\exp\!\left(-C\varepsilon^{-d/2}\right)
\end{equation}
for some $C>0$. Taking the double logarithm in \eqref{eq:IDS-Lifshitz-upper} we arrive at
\[
\frac{\log|\log N(E_0+\varepsilon)|}{\log\varepsilon}
\leq -\frac d2+\frac{\log C}{\log\varepsilon}.
\]
Letting $\varepsilon\to 0^+$ yields
\eqref{eq:upperLifshitz}.
\end{proof}

\section*{Acknowledgments}
\addcontentsline{toc}{section}{Acknowledgements}

MC was partially supported by EPSRC Fellowship EP/X01021X/1 and by a Simons Fellowship. MC is a member of the GNAMPA research group of Indam, the Italian
National Institute for Higher Mathematics.  

MAH, MC and MT would like to thank the Isaac Newton
Institute for Mathematical Sciences, Cambridge, for support and hospitality during the programme
Geometric Spectral Theory and Applications, where work on this paper was undertaken. This work
was supported by EPSRC grant EP/Z000580/1.

HN gratefully acknowledges MT for his kind
invitation and warm hospitality during his visit to CERAMATHS,
where this work was initiated.

The research of MAH and MT was supported by Agence Nationale de
Recherche under the grant Modélisation mathématique et optimisation de la Fabrication Additive céramique
(Chaire de Professeur Junior).

% \bibliographystyle{plain}
% \bibliography{lit}

\addcontentsline{toc}{section}{References}

\end{document}